\documentclass[11pt]{article}
\usepackage[margin=1in]{geometry}
\usepackage{amsmath,amssymb,amsthm,mathtools}
\usepackage{xcolor}
\usepackage{tikz,microtype}
\usepackage[hidelinks]{hyperref}
\hypersetup{pdftitle={Prandtl--Batchelor Flows in Smooth Bounded Planar Domains},
 pdfauthor={Chen Gao, Zhiwu Lin, Jianfeng Zhao}}
\numberwithin{equation}{section}

\newtheorem{theorem}{Theorem}[section]
\newtheorem{lemma}[theorem]{Lemma}
\newtheorem{proposition}[theorem]{Proposition}
\newtheorem{remark}[theorem]{Remark}
\newtheorem{examples}[theorem]{Examples}
\newcommand{\para}[1]{\par\medskip\noindent\textbf{#1}\enspace\ignorespaces}

\newcommand{\R}{\mathbb{R}}
\newcommand{\Z}{\mathbb{Z}}
\newcommand{\Om}{\Omega}
\newcommand{\pOm}{\partial\Omega}
\newcommand{\eps}{\varepsilon}

\newcommand{\curl}{\operatorname{curl}}
\newcommand{\nn}{\mathbf{n}}
\newcommand{\nnin}{\mathbf{n}_{\mathrm{in}}}
\newcommand{\norm}[1]{\left\lVert #1\right\rVert}
\newcommand{\ip}[1]{\langle #1\rangle}

\definecolor{PBwall}{HTML}{1D344B}
\definecolor{PBline}{HTML}{187989}
\definecolor{PBcrit}{HTML}{BE481D}
\definecolor{PBbg}{HTML}{F0F8F9}
\definecolor{PBzero}{HTML}{6A398F}
\tikzset{pbwall/.style={draw=PBwall,line width=.75pt,fill=PBbg},
 pbinner/.style={pbwall,fill=white},
 pbline/.style={draw=PBline,line width=.44pt},
 pbsep/.style={draw=PBcrit,line width=.85pt},
 pbzero/.style={draw=PBzero,line width=.86pt,dash pattern=on 2pt off 1.42pt}}
\newcommand{\PBfigure}{%
}

\title{Prandtl--Batchelor Flows in Smooth Bounded Planar Domains}
\author{Chen Gao\thanks{School of Mathematical Sciences, University of Science and
Technology of China, Hefei 230026, China. Email: gaochen@amss.ac.cn.}
\and
Zhiwu Lin\thanks{School of Mathematical Sciences, Fudan University, Shanghai 200433,
China. Email: zwlin@fudan.edu.cn.}
\and
Jianfeng Zhao\thanks{School of Mathematics and Information Science \& Center for
Applied Mathematics of Guangxi \& Post-doctoral Research
Station of the First-level Discipline in Mathematics, Guangxi University, Nanning
530004, China. Email: zhaojianfeng@amss.ac.cn.}}
\date{}

\begin{document}
\maketitle

\begin{abstract}
We construct steady Navier--Stokes flows for all sufficiently small viscosities in any smooth bounded connected planar domain, with no convexity or simple connectivity assumption.
We prescribe a small perturbation of the tangential trace of a constant-vorticity Euler flow with no boundary stagnation points.
The streamlines need not be nested.
We allow arbitrarily many eddies, degenerate saddles and closed curves of stagnation points. In this perturbative regime we answer the Feynman--Lagerstrom question of how wall motion selects the interior vorticity.
In a domain with $m$ holes, the $m+1$ periodic Prandtl layers jointly determine, near the reference flow, the common vorticity of all the eddies and the $m$ inner boundary values of the normalized stream function.
For viscosity $\eps^2$ and perturbation amplitude $\eta$, the leading Euler--Prandtl approximation has velocity error $O(\eta\eps)$ uniformly up to the boundary.
The vorticity converges to a single constant at the same rate on compact subsets of the interior, including across separatrices.

The main difficulty is to prove linear stability without global streamline coordinates.
In the compactness argument we use adjoint Prandtl layers to recover the homogeneous linearized matching conditions.
The same invertible matrix that determines the response to wall motion then forces any interior limit of the normalized error to vanish.
Near the walls, the key to excluding concentration is a viscous estimate for the streamline average.
Although averaging eliminates the leading transport term, this estimate controls the zero mode at the same order as transport controls the nonzero modes.
\end{abstract}


\section{Introduction}
Consider a steady Euler flow of positive constant vorticity with two eddies in a smooth simply connected vessel.
The loops of a figure-eight separatrix meet at a saddle point, as in Figure~\ref{fig:geometry}(b).
A particle circulating inside one loop never enters the other.
If we increase the wall speed only near the left end of the vessel, does the limiting vorticity change in the right eddy?

We construct steady Navier--Stokes flows for which the answer is yes.
The limiting vorticity increases by exactly the same amount in both eddies.
To first order, this increase is proportional to the integral of the change in wall speed against the strictly positive weight in Remark~\ref{rem:eddies}.
The vorticity converges even at the saddle and across both loops.
In a simply connected vessel, a single wall selects one vorticity for all the eddies, however many there are.

The weight is the square of the reference Euler speed at the wall.
For an ellipse of semiaxes $3B$ and $B$, the first-order response per unit arclength at the minor-axis tip is nine times that at the major-axis tip.
An increase in speed on one arc and a decrease on another may cancel in the weighted integral.
In this case a perturbation of size $\eta$ changes the interior Euler flow by $O(\eta^2)$ even if the boundary layer is of order $\eta$ (Remark~\ref{rem:variation}).

Prandtl \cite{Prandtl} and Batchelor \cite{Batchelor} related the constancy of vorticity in an eddy to the vanishing of its net viscous flux across closed streamlines.
In a bounded connected domain, Gui, Xie and Xu \cite{GXX} characterized the smooth Euler flows tangent to the boundary that arise as $L^\infty_{\rm loc}\cap H^1_{\rm loc}$ limits of steady Navier--Stokes flows with zero net flux through each boundary component.
They are precisely the constant-vorticity flows.
For prescribed wall velocities, one must still determine the constant and construct viscous flows attaining the given data.

Feynman and Lagerstrom \cite{FeynmanLagerstrom} proposed to select the vorticity by matching the interior Euler flow to a periodic Prandtl layer.
In a disk this gives the Batchelor--Wood formula \cite{Batchelor,Wood}. The Euler speed at the boundary equals the root mean square of the wall speed.

On an ellipse the Euler speed varies along the wall, so the same criterion still involves the unknown boundary layer profile.
For a belt moving counterclockwise at constant speed $V$ around a nearly circular ellipse of semiaxes $A,B$, Wood \cite[Section~4]{Wood} obtained the approximation $\omega\approx 2V/\sqrt{AB}$, the value for a disk of equal area with the same wall speed.

Fei, Gao, Lin and Tao \cite{FGLT1,FGLT2} justified the expansion for the Navier--Stokes equations in a disk and an annulus for small perturbations of circular flows.
For smooth simply connected domains, Drivas, Iyer and Nguyen \cite{DIN} solved the coupled selection and periodic Prandtl problem for small perturbations.
In a periodic channel with one stationary wall, Fei, Pan and Zhao \cite{FPZ} justified the expansion when the limiting Couette flow vanishes at that wall.
For steady MHD flows in a disk, Gao, Lin and Zhao \cite{GLZ} derived a coupled Wood law for the velocity and magnetic field.
In a periodic channel with oppositely moving walls, Jia and Tao \cite{JiaTao} justified the expansion across an interior zero of the limiting shear and proved locally uniform convergence of the vorticity.
Gao, Pan, Xin and Zhao \cite{GPXZ} justified the expansion for the compressible Navier--Stokes--Fourier system in a disk in the vanishing viscosity and low Mach number limits.\footnote{For periodic shear layers see \cite{GVM}, and for the disk and annulus see \cite{DormyMoffatt,Kim,KimLee}. For flows with inflow data, Guo and Nguyen \cite{GuoNguyen} and Guo and Iyer \cite{GuoIyer1,GuoIyer2,GuoIyer3} studied expansions over a plate. Iyer \cite{IyerDisk} treated a rotating disk. Gao and Zhang \cite{GaoZhang1,GaoZhang2} considered shear and non-shear Euler flows. Iyer and Masmoudi \cite{IyerMasmoudi1,IyerMasmoudi2} justified the expansion on the entire half-line near the Blasius profile, and Gao and Xin \cite{GaoXin} treated a convergent channel.}

The streamlines in Figure~\ref{fig:geometry}(a) are nested ellipses.
In a disk with rigid rotation, the velocity gradient is skew-symmetric and transport along streamlines commutes with the Laplacian.
Both properties fail in (a).
The resulting terms in the energy and positivity estimates need not be small even for the reference flow.

In the nonconvex vessel in (c), two heteroclinic orbits join the saddles and enclose the middle eddy.
In Figure~\ref{fig:geometry}(d) the two saddles lie on different levels.
One homoclinic loop encloses both loops of the other saddle.
In (e) four branches share a tangent, while in (f) two branches form a cusp.
Our stability argument requires no assumptions on the connections between saddles or the order of contact of the separatrices.

How many parameters must the boundary layers determine?
In an annulus the circular velocity $Ar+B/r$ has vorticity $2A$ for every $B$.
If the two boundary values of this velocity have opposite signs, the velocity vanishes on the entire circle $r=\sqrt{-B/A}$ in Figure~\ref{fig:geometry}(g).
With $m$ holes, fixing the vorticity leaves $m$ free constants in the normalized stream function.
We show that matching all $m+1$ layers to one Euler flow determines the $m+1$ parameters locally.
\textbf{Each new hole adds one parameter to be determined. An additional eddy introduces none.}

\subsection{Formulation and main result}\label{sec:formulation}
\begingroup
\setlength{\abovedisplayskip}{5pt}
\setlength{\belowdisplayskip}{5pt}
\setlength{\belowdisplayshortskip}{3pt}
Let $\Omega\subset\mathbb R^2$ be a smooth bounded connected domain with boundary components $\Gamma_0,\ldots,\Gamma_m$, where $\Gamma_0$ is the outer boundary.
Write $\nn$ for the outward unit normal and set $J(x_1,x_2)=(x_2,-x_1)$.
We use $u=J\nabla\Psi$ and $\omega=\partial_1u_2-\partial_2u_1=-\Delta\Psi$.
For a divergence-free velocity tangent to the boundary, fix $x_0\in\Omega$ and set
\[
 \Psi(x)=\int_{x_0}^x(-Ju)\cdot dy.
\]
For any counterclockwise simple closed curve $C$ in $\Omega$, Green's theorem gives
\[
 \oint_C(-Ju)\cdot dy
 =-\sum_{\Gamma_i\ \mathrm{inside}\ C}\int_{\Gamma_i}u\cdot\nn\,ds=0.
\]
The integral defining $\Psi$ is therefore independent of the path.
Thus $\Psi$ is single-valued and constant on each $\Gamma_i$.
We then add a constant to $\Psi$ so that $\Psi|_{\Gamma_0}=0$.

Let $\Psi_*$ and $H_\ell$ solve
\begin{equation}\label{eq:PsiH}
 -\Delta\Psi_*=1,\quad \Psi_*|_{\partial\Omega}=0,\qquad
 \Delta H_\ell=0,\quad H_\ell|_{\Gamma_i}=\delta_{i\ell},\quad 1\le\ell\le m .
\end{equation}
The normalized stream functions of constant-vorticity Euler flows form the space
\begin{equation}\label{eq:E}
 \mathcal E=\left\{a\Psi_*+\sum_{\ell=1}^m b_\ell H_\ell\,\colon\,
 (a,b_1,\ldots,b_m)\in\mathbb R^{m+1}\right\}.
\end{equation}
Here $a$ is the vorticity and $b_\ell$ is the value of the stream function on $\Gamma_\ell$.
For $G\in\mathcal E$ we have $(J\nabla G\cdot\nabla)J\nabla G=\nabla(|\nabla G|^2/2+aG)$.
Fix $\bar\Psi\in\mathcal E$ with $\partial_n\bar\Psi\ne0$ on $\partial\Omega$ and set
\begin{equation}\label{eq:sigma}
 \sigma=\operatorname{sgn}(-\partial_n\bar\Psi),\qquad
 \tau=-\sigma J\nn,\qquad e=-\sigma\partial_n\bar\Psi>0 .
\end{equation}
\endgroup
Thus $J\nabla\bar\Psi=e\tau$ on the wall.
Write $\sigma_i,e_i$ for the restrictions to $\Gamma_i$.
Each $\sigma_i$ is constant and the signs can be prescribed independently when choosing $\bar\Psi$.
For equal signs use $\pm\Psi_*$.
For mixed signs take the harmonic function with values $0$ where $\sigma_i=1$ and $1$ where $\sigma_i=-1$, then subtract its value on $\Gamma_0$.
The Hopf lemma gives the prescribed signs in both cases.

For $f\in C^\infty(\partial\Omega)$ and $\eta\ge0$ small enough that $e+\eta f>0$, consider
\begin{equation}\label{eq:NS}
 \begin{cases}
 -\eps^2\Delta U^\eps+(U^\eps\cdot\nabla)U^\eps+\nabla p^\eps=0,\quad
 \nabla\cdot U^\eps=0 & \text{in }\Omega,\\
 U^\eps=(e+\eta f)\tau & \text{on }\partial\Omega .
 \end{cases}
\end{equation}

Write $U^\eps=J\nabla\Psi^\eps$ and $\omega^\eps=\operatorname{curl} U^\eps$.
We seek $\Psi$ near $\bar\Psi$ and write
\[
 \Psi=a_0\Psi_*+\sum_{\ell=1}^m b_{0\ell}H_\ell,\qquad
 U^e=J\nabla\Psi\quad\text{in }\Omega,\qquad
 E=-\sigma\partial_n\Psi\quad\text{on }\partial\Omega .
\]

On each wall let $s$ be arclength in the direction $\tau$, $L$ the length of the wall, $\rho$ the inward normal distance and $Y=\rho/\eps$.
The profile $(U,V)$ is $L$-periodic in $s$ and satisfies
\begin{equation}\label{eq:Prandtl-lead}
 \begin{cases}
 U\partial_s U+V\partial_Y U-\partial_{YY}U=EE',\qquad
 \partial_s U+\partial_Y V=0,\quad U>0,\\
 U(s,0)=e(s)+\eta f(s),\quad V(s,0)=0,\quad
 \lim_{Y\to\infty} U(s,Y)=E(s).
 \end{cases}
\end{equation}
Choose cutoffs $\chi_b(\rho)$ equal to one near the walls and supported in disjoint boundary collars.
Extend the cutoff terms by zero outside these collars.
\begin{theorem}\label{thm:main}
Let $\Omega,\bar\Psi$ and $f$ be as above.
There exist $\eta_*,\eps_*,C>0$ such that for $0\le\eta\le\eta_*$ one can choose $\Psi\in\mathcal E$ and a solution of \eqref{eq:Prandtl-lead} on each boundary component with
\[
 \norm{\Psi-\bar\Psi}_{C^2(\overline{\Omega})}
 +\norm{U-E}_{L^\infty(\partial\Omega\times\mathbb R_+)}\le C\eta .
\]
For every $0<\eps\le\eps_*$, problem \eqref{eq:NS} admits a smooth solution $(U^\eps,p^\eps)$ such that
\begin{equation}\label{eq:expansion}
 \norm{U^\eps-U^e-\chi_b(\rho)\big(U(s,\rho/\eps)-E(s)\big)\tau(s)}_{L^\infty(\Omega)}
 \le C\eta\eps .
\end{equation}
Moreover, for every $K_0\Subset\Omega$,
\begin{equation}\label{eq:vorticity}
 \norm{\omega^\eps-a_0}_{L^\infty(K_0)}\le C_{K_0}\eta\eps .
\end{equation}
\end{theorem}

\begingroup
\setlength{\abovedisplayskip}{7pt}\setlength{\belowdisplayskip}{7pt}
\medskip\begin{remark}\label{rem:variation}\normalfont
Write $\Psi=\Psi(\eta)$ and $a_0=a_0(\eta)$ for the selected stream function and its vorticity, with $\Psi(0)=\bar\Psi$.
By Proposition~\ref{prop:Q}, the locally unique matched profiles depend smoothly on $\eta$.
Differentiating the matching conditions at $\eta=0$ gives, for $G=\Psi'(0)\in\mathcal E$,
\[
-\int_{\Gamma_i} e_i^2\partial_nG\,ds
 =\sigma_i\int_{\Gamma_i}e_i^2 f\,ds,\qquad 0\le i\le m .
\]
In the basis $\Psi_*,H_1,\ldots,H_m$ this system is invertible by Proposition~\ref{prop:Q}. If the right-hand side vanishes, then $G=0$ and $\Psi(\eta)-\bar\Psi=O(\eta^2)$ even if the boundary layer is of order $\eta$.

The first row $\lambda_0,\ldots,\lambda_m$ of the inverse depends only on $\Omega$ and $\bar\Psi$. It gives
\[
 a_0'(0)=\sum_{i=0}^m\lambda_i\sigma_i\int_{\Gamma_i}e_i^2 f\,ds,
 \qquad \lambda_i>0.
\]
Indeed, take $f=\sigma_k$ on $\Gamma_k$ and zero elsewhere. Then $a_0'(0)=\lambda_k\int_{\Gamma_k}e_k^2\,ds$.
If $\lambda_k\le0$, then $\Delta G=-a_0'(0)\ge0$.
The $k$th equation rules out constant $G$. On the boundary component where $G$ attains its maximum, the Hopf lemma gives $\partial_nG>0$, contradicting the first identity.
\end{remark}

\setlength{\abovedisplayskip}{6pt}\setlength{\belowdisplayskip}{6pt}
\medskip\begin{remark}\label{rem:eddies}\normalfont
If $m=0$, then $\bar\Psi=\bar a\Psi_*$, $\Psi=a_0\Psi_*$ and
\[
 \frac{a_0(\eta)}{\bar a}
   =1+\eta\,\frac{\int_{\partial\Omega}e^2 f\,ds}
                       {\int_{\partial\Omega}e^3\,ds}+O(\eta^2).
\]
For $\bar a>0$, every nonzero $f\ge0$, however localized, gives $a_0'(0)>0$.
The limiting vorticity increases by the same amount in every eddy.
All Euler streamlines and stagnation points stay in place, and \eqref{eq:vorticity} holds across every separatrix.

For the ellipse $x^2/A^2+y^2/B^2=1$ with $A>B$, the response per unit arclength is proportional to $e^2$. Since $\bar\Psi$ is a multiple of $1-x^2/A^2-y^2/B^2$, we have
\[
 \frac{e(0,B)^2}{e(A,0)^2}=\frac{A^2}{B^2}.
\]
For identical speed increases on equal arcs shrinking to the two tips, the ratio of the first variation at the minor-axis tip to that at the major-axis tip tends to $(A/B)^2$, or nine when $A=3B$.
\end{remark}

\begin{figure}[htbp]
\centering
\resizebox{.95\linewidth}{!}{\PBfigure}
\par\smallskip
\begin{minipage}{.99\linewidth}\small
\refstepcounter{figure}\label{fig:geometry}\textbf{Figure \thefigure.}
Reference Euler flows.
Dots mark centers, diamonds mark saddles and open circles mark degenerate stagnation points.
Orange curves are separatrices and purple dashes mark stagnation curves.
Vertical magnifications in (b)--(f) are $2.5,7,7,3,1.5$, respectively.
\end{minipage}
\end{figure}
\begin{examples}\label{ex:geometry}\normalfont
Panel (a) shows the level curves of a quadratic stream function.
In (b)--(f) set $z=x+iy$ and $\bar\Psi=\delta\operatorname{Re}p(z)-y^2/2$.
Then $-\Delta\bar\Psi=1$.
Take the component of $\{\bar\Psi>0\}$ containing $0$.
Let $p=2-T_{2N}$, where $T_k(\cos\theta)=\cos k\theta$.
For each $N\ge1$ and sufficiently small $\delta>0$ there are $N$ centers and $N-1$ saddles.
Indeed, $\delta^{-1}\bar\Psi(x,\sqrt{2\delta}\,s)\to p(x)-s^2$ in $C^2_{\rm loc}$.
The limiting zero level is a regular oval. On a fixed rectangle containing it, the rescaled function is even and strictly concave in $s$ for small $\delta$. Hence its critical points lie on the axis and correspond to the alternating extrema of $p$.
Cases (b) and (c) have $N=2,3$.
Adding $3z/4$ to $2-T_6$ separates the saddle values in (d).

In (e) and (f) take $p=0.15+z^4-z^6$ and $p=0.08+z^3-z^4$, respectively.
In both cases $D^2\bar\Psi(0)=\operatorname{diag}(0,-1)$.
In (e) four branches share a tangent, $y\sim\pm\sqrt{2\delta}\,x^2$.
In (f) two branches form a cusp, $y\sim\pm\sqrt{2\delta}\,x^{3/2}$ for $x>0$.

Panel (g) shows the circle of stagnation points in the counter-rotating annulus described above.

In (h) set $z=F(w)=w/(1-w^2/5)$ for $|w|<\sqrt5$ and $4\partial_z\bar\Psi=w/(w^2-1/5)-\bar z$.
The map $F$ is one-to-one since $F(v)=F(w)$ implies $(v-w)(1+vw/5)=0$.
The differential $wF'(w)\,dw/(w^2-1/5)$ has real residues at both poles, so $\bar\Psi$ is single-valued and $-\Delta\bar\Psi=1$.
The stagnation condition reduces to $(1-|w|^2)(w+\bar w/5)=0$, giving a noncircular curve $F(\{|w|=1\})$ and a saddle at $0$.
Choose regular levels just outside this curve and around each pole as walls.
Subtract the value on the outer wall to normalize $\bar\Psi$.

On $\{1/2<|z^m-1|<5/2\}$, $\bar\Psi=\log((5/2)/|z^m-1|)$ is harmonic.
For $m\ge2$, $2m$ branches meet at $0$, forming $m$ loops around the holes, as in (i) for $m=3$.
\end{examples}
\par\endgroup

\subsection{Main difficulties and strategy of the proof}\label{sec:strategy}
\noindent\textbf{Selection of the interior flow.}
Fix $\Psi\in\mathcal E$ near $\bar\Psi$ and retain the wall data in \eqref{eq:Prandtl-lead}, leaving the far-field velocity free.
Passing to the limit as $Y\to\infty$ in the tangential equation shows that on each $\Gamma_i$, $U_i(s,\infty)^2-E_i(s)^2$ is a constant $F_i(\Psi,\eta)$.
The $m+1$ layers match the same interior flow if $F=(F_0,\ldots,F_m)=0$.
Linearization gives
\[
 D_\Psi F(\bar\Psi,0)[G]=0
 \quad\Longleftrightarrow\quad
 \int_{\Gamma_i}e_i^2\partial_nG\,ds=0\quad(0\le i\le m).
\]
For $G\in\mathcal E$, we may change its sign so that $-\Delta G\ge0$.
A nonconstant $G$ attains its minimum on a whole boundary component, where the Hopf lemma contradicts the corresponding integral condition.
Thus $G=0$ by normalization, and the implicit function theorem gives local solvability.
If all lower-order Euler vorticities are constant, the $k$th-order Euler vorticity $\omega_k^e$ satisfies $J\nabla\Psi\cdot\nabla\omega_k^e=0$. Thus we may again choose $\omega_k^e$ constant.
Differentiating the leading profiles with respect to the Euler parameters then gives the same invertible matrix $D_\Psi F(\Psi(\eta),\eta)$ at every higher order.

\para{Linear stability.}
Let $v=J\nabla\Phi$ solve the velocity equations linearized about the approximate solution with right-hand side $g$ and homogeneous boundary data.
Set $T=U^e\cdot\nabla$.
Write $S$ for the symmetric part of $DU^e$.
The leading Euler term in the energy identity is $\int_\Omega(\nabla\Phi)^TS\nabla\Phi$.
Since $\Delta U^e=0$, the commutator in the positivity estimate is $\Delta(T\Phi)-T(\Delta\Phi)=2S:D^2\Phi$.
The energy and positivity estimates of Section~\ref{sec:linear} give
\[
 \eps\norm{\Delta\Phi}_{2}+\norm{\nabla(T\Phi)}_{2}
 \le C\big(\norm{\nabla\Phi}_{2}+\norm{g}_{2}\big).
\]
The coefficient of $\norm{\nabla\Phi}_{2}$ need not be small even at $\eta=0$.
In Lemma~\ref{lem:compactness} we use a compactness argument to prove $\norm{\nabla\Phi}_{2}\le C\eps^{-2}\norm{g}_{2}$.
If this estimate fails, we can take $\eps_j,\eta_j\to0$ with
$\norm{\nabla\Phi_j}_{2}=1$, $\norm{g_j}_{2}=o(\eps_j^2)$ and $\Phi_j\rightharpoonup\Phi_0$ in $H^1$.
Our treatment of the interior limit and of the nonzero modes near the walls was inspired by the compactness argument in an early draft of Gao and Lin's work on internal layers \cite[Section~2]{GaoLin}. We developed our argument independently of Jia and Tao \cite[Section~3]{JiaTao}.

\para{The interior limit.}
The limiting vorticity of the remainder is constant along each regular streamline of the reference flow.
To compare neighboring streamlines we need zero flux across each of them.
Taking the curl loses $m$ circulation conditions, so we test the velocity equation directly along streamlines of the approximate flow.
This gives zero flux even around holes.
The vorticity is therefore constant in every annulus of regular streamlines.
In Figure~\ref{fig:geometry}(b) the same regular value can label one curve in each eddy. We may test in either annulus separately.
Analyticity of $\bar\Psi$, Sard's theorem and the coarea formula imply that these annuli cover $\Omega$ up to a null set.
An interior estimate with cutoffs constant along the approximate streamlines gives $H^1_{\rm loc}$ regularity of the limiting vorticity. Its weak gradient therefore vanishes almost everywhere.
It is therefore a single constant on $\Omega$, regardless of how the annuli meet at critical levels.
Hence $\Phi_0\in\mathcal E$.

\para{The linearized matching conditions.}
Weak $H^1$ convergence does not preserve $\partial_n\Phi_j=0$.
We need only one integral condition on each wall.
Near $\Gamma_i$ set $\bar\Theta_0=\tfrac12(\bar\Psi-\bar\Psi|_{\Gamma_i})^2$.
Then $\bar\Theta_0=\partial_n\bar\Theta_0=0$ and $\Delta\bar\Theta_0=e_i^2$ on $\Gamma_i$.
To cancel transport we replace $\bar\Psi$ by the approximate stream function and take a cutoff constant along its streamlines.
The bound $O(\eta_j\eps_j^{3/2})$ on the vorticity coupling term is insufficient after division by $\eps_j^2$.
We add a boundary layer corrector to the quadratic test function.
In von Mises coordinates, the derivative of the corrected profile with respect to the Prandtl stream function solves the adjoint linearized Prandtl equation.
This cancels the leading terms from viscosity and vorticity coupling.
The error in the integral identity is then $o(\eps_j^2)$.
Dividing by $\eps_j^2$ and passing to the limit, we obtain
\[
 \int_{\Gamma_i} e_i^2\partial_n\Phi_0\,ds=0,\qquad 0\le i\le m.
\]
These are exactly the equations in Remark~\ref{rem:variation} with $f=0$. Equivalently,
\[
 D_\Psi F(\bar\Psi,0)[\Phi_0]=0.
\]
This matrix also determines the higher-order Euler corrections at $\eta=0$.
Its invertibility gives $\Phi_0=0$.

\para{Excluding concentration at the walls.}
Interior compactness leaves open the possibility that the entire $L^2$ mass of $v_j=J\nabla\Phi_j$ concentrates near the boundary.
We need a positive lower bound on the Euler speed only near the walls.
For $\Psi_j=\Psi(\eta_j)$, let $T_j$ and $S_j$ be the corresponding Euler transport operator and symmetric velocity gradient.
Near $\Gamma_i$ set $\phi_j=\Phi_j-\Phi_j|_{\Gamma_i}$, $A_j=|\nabla\Psi_j|^2$ and $n_{\perp,j}=\nabla\Psi_j/\sqrt{A_j}$.
For the pure normal second derivative of $\phi_j$ we have only an $O(\eps_j^{-1})$ bound in $L^2$.
Since $\operatorname{tr}S_j=0$, its coefficient in $\Delta(T_j\phi_j)-T_j(\Delta\phi_j)$ is $2n_{\perp,j}^TS_j n_{\perp,j}=-T_j\log A_j$.
Thus the multiplier $A_j^{-1}T_j(A_j\phi_j)=T_j\phi_j+(T_j\log A_j)\phi_j$ cancels this derivative and controls the nonzero modes of $A_j\phi_j$.

By the Poincar\'e inequality along Euler streamlines, only the zero mode $\overline{A_j\phi_j}$ remains.
Here the bar denotes the time average along each such streamline.
Dividing the nonzero part of $A_j\phi_j$ by $A_j$ and averaging shows that $\overline{A_j\phi_j}$ tends to zero in $H^1$ with respect to the streamline label if and only if $\overline{\phi_j}$ does. Averaging removes the leading transport term, leaving only viscosity to control this zero mode.
In the compressible problem, Gao, Pan, Xin and Zhao \cite[Section~6]{GPXZ} used weights depending on the stream function of the mass flux. Following their idea, we estimate the derivative of $\overline{\phi_j}$ by testing with a function constant along streamlines of the full approximate flow.
This cancels the transport term, including its boundary layer contribution.
Here the second normal derivative of the test function vanishes at the wall.
This improves the bound on the vorticity coupling term from $O(\eta_j\eps_j^{3/2})$ to $O(\eta_j\eps_j^2)$.
No boundary layer corrector is needed.
After division by the viscosity, the estimate for the zero mode has the same order in $\eps_j$ as the estimate for the nonzero modes.
Thus $\norm{\nabla\Phi_j}_{2}\to0$, a contradiction.

Section~\ref{sec:compactness} proves Lemma~\ref{lem:compactness}.
In Section~\ref{sec:nonlinear} we combine the stability estimate with the approximation of Section~\ref{sec:construction} to solve the nonlinear problem by contraction.

\section{Construction of the approximate solution}
\label{sec:construction}

On each boundary component, let $\gamma(s)$ be an arclength parametrization in
the direction of $\tau$, with $s\in\R/L\Z$. Write $\nnin=-\nn$ and
$\nn_s=\kappa\tau$. Choose $\rho_b>0$ so small that the boundary collars
$x=\gamma(s)+\rho\nnin(s)$, $0\le \rho<3\rho_b$, are pairwise disjoint and
$H=1-\rho\kappa(s)\ge1/2$. In the coordinates $(s,\rho)$ we have
\[
\nabla g=H^{-1}g_s\tau+g_{\rho}\nnin,\qquad
J\nabla g=\sigma(g_{\rho}\tau-H^{-1}g_s\nnin),\qquad dx=H\,ds\,d\rho.
\]
It follows that
\begin{equation}
\label{eq:coords}
\Delta g=H^{-1}\partial_{\rho}(Hg_{\rho})+H^{-1}\partial_s(H^{-1}g_s),\qquad
J\nabla g\cdot\nabla h=\frac{\sigma}{H}(g_{\rho}h_s-g_sh_{\rho}).
\end{equation}
We introduce the Prandtl coordinates $(s,Y)$, where $Y=\rho/\eps$ is the fast
normal variable. Set $\langle Y\rangle=(1+Y^2)^{1/2}$ and choose the cutoff so
that $\chi_b=1$ on $[0,\rho_b]$ and $\chi_b=0$ on $[2\rho_b,\infty)$.

\subsection{A periodic problem on the half-line and its far-field constant}

On $T_L\times\R_+$, where $T_L=\R/L\Z$, define for each integer $d\ge0$ and each $\gamma\ge0$
\[
\norm{u}_{d,\gamma}^2=\sum_{2i+j\le2d}\int_0^\infty\int_0^L
e^{2\gamma\xi}|\partial_l^i\partial_\xi^ju|^2\,dl\,d\xi .
\]

\begin{lemma}
\label{lem:half-line}
Let $E(l)>0$ be smooth and $L$-periodic, and let $\delta=\pm1$. Suppose that
$\norm{F}_{d,\gamma}+\norm{b}_{H^{d+1}(T_L)}<\infty$ for some sufficiently
small $\gamma>0$. Then the problem
\begin{equation}
\label{eq:half-line}
\delta w_l-E(l)w_{\xi\xi}=F,\qquad w(l,0)=b(l)
\end{equation}
admits a unique periodic solution $w$ and a unique constant $c$ such that
$\norm{w-c}_{d+1,\gamma}<\infty$. Moreover,
\begin{equation}
\label{eq:c-formula}
c=\frac{\displaystyle\int_0^L E(l)b(l)\,dl
+\int_0^\infty\int_0^L\xi F(l,\xi)\,dl\,d\xi}
{\displaystyle\int_0^L E(l)\,dl},
\qquad
|c|+\norm{w-c}_{d+1,\gamma}\le C_{d,\gamma,E}\bigl(\norm{F}_{d,\gamma}
+\norm{b}_{H^{d+1}(T_L)}\bigr).
\end{equation}
\end{lemma}

\begin{proof}
Set $\theta=\int_0^lE(s)\,ds$ and $P=\int_0^LE(s)\,ds$. Then
\[
\delta w_\theta-w_{\xi\xi}=G:=F/E,\qquad w(\theta,0)=b(\theta).
\]
The subscript $0$ denotes the average over $0\le\theta\le P$. Since
$w_0'\in H^1(\R_+)$, the zero mode satisfies
\[
-w_0''=G_0,\qquad w_0(0)=b_0,\qquad w_0'(\infty)=0.
\]
Integrating twice, we obtain
\[
w_0(\xi)=c-\int_\xi^\infty(z-\xi)G_0(z)\,dz,\qquad
c=b_0+\int_0^\infty zG_0(z)\,dz .
\]
The formula for $c$ in \eqref{eq:c-formula} follows from $d\theta=E(l)\,dl$.
Since $(1+z)e^{-\gamma z}$ is integrable, Young's inequality applied to
$w_0-c$ and $w_0'$, together with $w_0''=-G_0$, gives the estimate for the
zero mode.

For the nonzero modes, write $w-w_0=e^{-\xi}(b-b_0)+e^{-\gamma\xi}u$. Then
$u_0=0$, $u(\theta,0)=0$, and
\[
\delta u_\theta-u_{\xi\xi}=g-2\gamma u_\xi+\gamma^2u,\qquad
g=e^{\gamma\xi}(G-G_0)+e^{-(1-\gamma)\xi}(b-b_0-\delta b_\theta).
\]
Expand $g$ in sines and cosines in $\theta$. We first retain finitely many
terms and solve on $0<\xi<M$ with the additional condition $u(\theta,M)=0$.
Squaring the left-hand side and integrating by parts, we obtain by periodicity
and the zero boundary values at both ends
\[
\norm{\delta u_\theta-u_{\xi\xi}}_2^2=\norm{u_\theta}_2^2+\norm{u_{\xi\xi}}_2^2
+\delta\iint\partial_\theta|u_\xi|^2
=\norm{u_\theta}_2^2+\norm{u_{\xi\xi}}_2^2 .
\]
We also have $\norm{u}_2\le C_P\norm{u_\theta}_2$ and
$\norm{u_\xi}_2^2\le\norm{u}_2\norm{u_{\xi\xi}}_2$. For $\gamma>0$ sufficiently
small, we can absorb the two terms involving $\gamma$ to obtain
\[
\norm{u}_2+\norm{u_\theta}_2+\norm{u_\xi}_2+\norm{u_{\xi\xi}}_2\le
C_P\norm{g}_2 .
\]
Each pair of sine and cosine coefficients solves a linear system of
second-order ODEs. The estimate above implies uniqueness for the homogeneous
problem and hence solvability of the inhomogeneous problem. Applying the same
estimate to $\partial_\theta^iu$ for $0\le i\le d$ controls all derivatives
with $2i+j\le2d+2$ and $j\le1$. For $j\ge2$ we use
$u_{\xi\xi}=\delta u_\theta-g+2\gamma u_\xi-\gamma^2u$ successively to reduce
the number of normal derivatives. Thus
\[
\norm{u}_{d+1,0}\le C_d\norm{g}_{d,0}\le
C_{d,\gamma,E}\bigl(\norm{F}_{d,\gamma}+\norm{b}_{H^{d+1}(T_L)}\bigr).
\]
The bounds are independent of both the number of terms and $M$. Letting both
tend to infinity and taking a weak limit gives the desired solution and
\eqref{eq:c-formula}. The same integral estimates hold on the half-line and
yield uniqueness.
\end{proof}

\subsection{Leading-order Prandtl equations and selection of the Euler flow}\label{sec:leading-prandtl}

For $\Psi\in\mathcal E$, write $E=-\sigma\partial_n\Psi$. In the formal expansion near
$\Gamma_i$, let $\psi$ denote the leading term of
$\sigma\bigl(\Psi^\eps(s,\eps Y)-\Psi^\eps|_{\Gamma_i}\bigr)/\eps$ and set
$U=\psi_Y$, $V=-\psi_s$. Then $\psi(s,0)=0$. Taking the negative curl of the
momentum equation and using \eqref{eq:coords}, we find that the coefficient of
$\sigma/\eps$ in the stream function equation is
\[
-\psi_{YYYY}+\psi_Y\psi_{sYY}-\psi_s\psi_{YYY}
=\partial_Y(UU_s+VU_Y-U_{YY}).
\]
The matching conditions $U\to E$, $U_s\to E'$, $V=O(1+Y)$ and
$YU_Y,U_{YY}\to0$ determine the constant of integration in $Y$ to be $EE'$.
Thus the leading-order system is
\begin{equation}
\label{eq:lead}
\begin{gathered}
UU_s+VU_Y-U_{YY}=EE',\qquad U_s+V_Y=0,\\
U(s,0)=e(s)+\eta f(s),\quad V(s,0)=0,\quad
\lim_{Y\to\infty}U(s,Y)=E(s).
\end{gathered}
\end{equation}
To find a positive periodic profile, we use the von Mises coordinates
$(l,\xi)=(s,\psi(s,Y))$. We use the same notation for a function in either
coordinate system. The derivatives $\partial_l$ and $\partial_s$ are taken at
fixed $\xi$ and $Y$, respectively. The chain rule gives
$\partial_s=\partial_l-V\partial_\xi$ and $\partial_Y=U\partial_\xi$, so that
\[
UU_s+VU_Y=(U^2/2)_l,\qquad U_Y=(U^2/2)_\xi,\qquad U_{YY}=U(U^2/2)_{\xi\xi}.
\]
Setting $Q=U^2-E^2$, we obtain
\begin{equation}
\label{eq:Q}
Q_l-UQ_{\xi\xi}=0,\qquad U=(E^2+Q)^{1/2},\qquad
Q(l,0)=(e+\eta f)^2-E^2,\qquad Q(l,\infty)=0.
\end{equation}
For $G\in\mathcal E$, let $|G|$ denote the length of its coefficient vector in
\eqref{eq:E}. Let $Q_i=U_i^2-E_i^2$ denote the profile on $\Gamma_i$. We write $\norm{Q}_{d,\gamma}$ for the sum of the norms over all
boundary layers.

\begin{proposition}
\label{prop:Q}
Fix an integer $d\ge3$ and a sufficiently small $\gamma>0$. For all
sufficiently small $\eta\ge0$, the system \eqref{eq:Q} has a unique solution
$(\Psi,Q)$ with $|\Psi-\bar\Psi|+\norm{Q}_{d+1,\gamma}$ sufficiently small.
Moreover,
\[
|\Psi-\bar\Psi|+\norm{Q}_{d+1,\gamma}\le C_d\eta,\qquad
U\ge\tfrac12\min_{\pOm}e .
\]
\end{proposition}

\begin{proof}
\textit{Far-field constants for a given interior flow.} Fix the wall velocity
$e+\eta f$ with $|\eta|$ sufficiently small. Let
\[
\Psi=a\Psi_*+\sum_{\ell=1}^{m}b_\ell H_\ell,\qquad E=-\sigma\partial_n\Psi
\ \ \text{on }\pOm .
\]
We allow $a,b_1,\dots,b_m$ to vary independently near the corresponding
coefficients of the reference flow $\bar\Psi$. On each boundary component we
retain the equation and wall value in \eqref{eq:Q} and relax the far-field
condition to
\[
Q=c+z,\qquad c\in\R,\qquad \norm{z}_{d+1,\gamma}<\infty .
\]
Let $S^e(F,b)$ denote the solution in this class of
$w_l-ew_{\xi\xi}=F$, $w(l,0)=b(l)$, given by Lemma~\ref{lem:half-line}. We then
have
\begin{equation}
\label{eq:Q-fixed}
Q=S^e\bigl((U-e)Q_{\xi\xi},\,(e+\eta f)^2-E^2\bigr),\qquad U=(E^2+Q)^{1/2}.
\end{equation}
With respect to the norm $|c|+\norm{z}_{d+1,\gamma}$, the right-hand side is
smooth near $(Q,\Psi,\eta)=(0,\bar\Psi,0)$. Indeed,
\[
U-e=\sqrt{E^2+c}-e+\frac{z}{U+\sqrt{E^2+c}},\qquad Q_{\xi\xi}=z_{\xi\xi}.
\]
The term $\sqrt{E^2+c}-e$ depends only on $l$. Differentiating the product, we
estimate the factor carrying the most derivatives in weighted $L^2$ and the
others by $H^2\hookrightarrow L^\infty$. This gives
\[
\norm{(U-e)Q_{\xi\xi}}_{d,\gamma}\le
C_d\bigl(|\Psi-\bar\Psi|+|c|+\norm{z}_{d+1,\gamma}\bigr)\norm{z}_{d+1,\gamma}.
\]
The same product estimates apply to derivatives of all orders with respect to
$(Q,\Psi,\eta)$. At the reference point, $U=e$ and $Q=0$, so the derivative of
the right-hand side of \eqref{eq:Q-fixed} with respect to $Q$ vanishes. Moving
the right-hand side to the left therefore gives a map whose derivative in $Q$
is the identity. By the implicit function theorem, each $Q_i$ exists, is unique
near zero and depends smoothly on $(\Psi,\eta)$.

Recalling that $Q=U^2-E^2$, we define
\begin{equation}
\label{eq:F}
F_i(\Psi,\eta)=\lim_{\xi\to\infty}Q_i(l,\xi)=U_i(s,\infty)^2-E_i(s)^2,
\qquad F=(F_0,\dots,F_m).
\end{equation}
Each $F_i$ is independent of $s$. Since $c+z\mapsto c$ is bounded and linear,
$F$ is smooth. To impose $U(s,\infty)=E(s)$ on every boundary component, we
must choose $a,b_1,\dots,b_m$ so that
\[
F\Bigl(a\Psi_*+\sum_{\ell=1}^{m}b_\ell H_\ell,\eta\Bigr)=0.
\]

\smallskip
\noindent\textit{Selection of the interior flow by the far-field conditions.}
At $\eta=0$ we have $\Psi=\bar\Psi$ and $Q_i=0$, whence $F(\bar\Psi,0)=0$. Let
$\lambda$ be any one of $a,b_1,\dots,b_m$. In differentiating with respect to
$\lambda$, we hold the wall velocity and all other parameters fixed. On
$\Gamma_i$,
\[
\partial_aE_i=-\sigma_i\partial_n\Psi_*,\qquad
\partial_{b_\ell}E_i=-\sigma_i\partial_nH_\ell .
\]
Differentiating the equation corresponding to \eqref{eq:Q-fixed} at
$(\bar\Psi,0)$ and using $Q_i=0$, we find
\[
(\partial_\lambda Q_i)_l-e_i(\partial_\lambda Q_i)_{\xi\xi}=0,\qquad
\partial_\lambda Q_i(l,0)=-2e_i\partial_\lambda E_i,\qquad
\partial_\lambda Q_i(l,\infty)=\partial_\lambda F_i .
\]
Periodicity gives
$\partial_{\xi\xi}\int_{\Gamma_i}e_i\partial_\lambda Q_i\,dl=0$. Since the
integral is bounded, it takes the same value at the wall and at infinity. Thus
\begin{equation}
\label{eq:dF}
\partial_\lambda F_i(\bar\Psi,0)
=-\frac{2}{\int_{\Gamma_i}e_i\,dl}\int_{\Gamma_i}e_i^2\,\partial_\lambda
E_i\,dl .
\end{equation}
Let $G=\alpha\Psi_*+\sum_{\ell=1}^{m}\beta_\ell H_\ell$. Multiplying the $i$th
row of the Jacobian matrix by $(\alpha,\beta_1,\dots,\beta_m)^T$ gives
\[
D_\Psi F_i(\bar\Psi,0)[G]
=\alpha\,\partial_aF_i(\bar\Psi,0)+\sum_{\ell=1}^{m}\beta_\ell\,
\partial_{b_\ell}F_i(\bar\Psi,0)
=\frac{2\sigma_i}{\int_{\Gamma_i}e_i\,dl}\int_{\Gamma_i}e_i^2\,\partial_nG\,dl .
\]
Hence $D_\Psi F(\bar\Psi,0)[G]=0$ if and only if
\begin{equation}
\label{eq:integral-cond}
\int_{\Gamma_i}e_i^2\,\partial_nG\,dl=0,\qquad 0\le i\le m.
\end{equation}
Replacing $G$ by $-G$ if necessary, we may assume that $-\Delta G=\alpha\ge0$.
If $G$ is nonconstant, the strong minimum principle implies that $G$ attains
its minimum on the boundary. Since $G$ is constant on each boundary component,
it attains its minimum on an entire component $\Gamma_i$. The Hopf lemma then
yields $\partial_nG<0$ on $\Gamma_i$, contradicting \eqref{eq:integral-cond}.
Thus $G$ is constant. Since $G|_{\Gamma_0}=0$, we have $G=0$ and hence
$\alpha=\beta_1=\cdots=\beta_m=0$. Thus
$D_\Psi F(\bar\Psi,0):\mathcal E\to\R^{m+1}$ is invertible. By the implicit function
theorem, for $|\eta|$ sufficiently small the equation $F(\Psi,\eta)=0$ has a
unique solution near $\bar\Psi$, given by
\[
\Psi(\eta)=a_0\Psi_*+\sum_{\ell=1}^{m}b_{0\ell}H_\ell,\qquad \Psi(0)=\bar\Psi.
\]
The coefficients depend smoothly on $\eta$, which gives the asserted bounds.
Since $D_\Psi F(\Psi(\eta),\eta)\to D_\Psi F(\bar\Psi,0)$ as $\eta\to0$, the
derivative on the left remains invertible for $|\eta|$ sufficiently small, with
\begin{equation}
\label{eq:G-bound}
|G|\le C\bigl|D_\Psi F(\Psi(\eta),\eta)[G]\bigr|,\qquad G\in\mathcal E .
\end{equation}
\end{proof}

For the interior flow selected above, \eqref{eq:Q-fixed} and
\eqref{eq:c-formula} give
\[
\int_{\Gamma_i}e_i\bigl(E_i^2-(e_i+\eta f)^2\bigr)\,dl
=\int_0^\infty\int_{\Gamma_i}\xi(U_i-e_i)\partial_{\xi\xi}Q_i\,dl\,d\xi .
\]
The right-hand side is $O(\eta^2)$. Expanding the left-hand side yields
\[
\int_{\Gamma_i}e_i^2(E_i-e_i)\,dl=\eta\int_{\Gamma_i}e_i^2f\,dl+O(\eta^2).
\]
In particular, if $\int_{\Gamma_i}e_i^2f\,dl=0$ on every boundary component,
then \eqref{eq:dF} and the invertibility of the derivative at the reference
point give $|\Psi-\bar\Psi|=O(\eta^2)$. Hereafter we write $\Psi=\Psi(\eta)$.

\smallskip
\noindent\textit{Return to physical coordinates.} Throughout the parameter
neighborhood considered above, $U\ge\frac12\min e$ and the inverse
transformation satisfies
\[
Y(l,\xi)=\int_0^\xi U(l,z)^{-1}\,dz,\qquad cY\le\xi\le CY .
\]
By \eqref{eq:F}, near $\Gamma_i$ we have
\[
U(s,Y)-U(s,\infty)=\frac{Q(l,\xi)-F_i}{U(s,Y)+U(s,\infty)} .
\]
The numerator and its parameter derivatives are bounded in the weighted norm.
Differentiating at fixed $(s,Y)$ gives
\[
\partial_\lambda\psi(s,Y)=-U(s,Y)\,\partial_\lambda Y(l,\xi)\big|_{(l,\xi)=
(s,\psi(s,Y))}=O(1+Y).
\]
Here $\partial_\lambda Y(l,\xi)$ is evaluated at fixed $(l,\xi)$. All the mixed
derivatives needed below grow at most polynomially in $Y$. For any fixed $j$,
we take $d$ sufficiently large and choose $0<\gamma_0<c\gamma$ so that
$e^{\gamma_0Y-\gamma\xi}$ absorbs these polynomial factors. The chain rule and
$H^2\hookrightarrow L^\infty$ then give
\begin{equation}
\label{eq:U-E-est}
\norm{U-E}_{j,\gamma_0}\le C_j\eta,\qquad
\norm{\partial_\lambda[U-U(\cdot,\infty)]}_{j,\gamma_0}\le C_j ,
\end{equation}
where the weighted norms are taken in $(s,Y)$. We first differentiate with
respect to the independent parameters $a,b_1,\dots,b_m$ and then evaluate at
$\Psi=\Psi(\eta)$. We use superscripts $e$ and $p$ for the Euler and Prandtl
profiles, respectively. The leading-order stream functions are
\begin{equation}
\label{eq:psi0}
\psi_0^e=\Psi,\qquad
\psi_0^p(s,Y)=-\int_Y^\infty(U-E)(s,y)\,dy .
\end{equation}
It follows that $\norm{\psi_0^p}_{j,\gamma_0}\le C_j\eta$. Since
$\psi(s,0)=0$, we have
$\psi=EY+\psi_0^p(s,Y)-\psi_0^p(s,0)$, and hence
\[
V=-E'Y+\partial_s\psi_0^p(s,0)-\partial_s\psi_0^p(s,Y).
\]

\subsection{Higher-order Euler corrections and boundary layer equations}

Fix an integer $K\ge2$. We index the profiles by the order of the tangential velocity.
Near $\Gamma_i$, the Euler and Prandtl stream functions of order $j$ enter the expansion as
$\eps^j\psi_j^e$ and $\sigma_i\eps^{j+1}\psi_j^p$, respectively. For $1\le k<K$, suppose that
the profiles of orders $0,\dots,k-1$ have been constructed.

\smallskip
\noindent\textit{Euler corrections and far-field conditions.} Write
$\omega_j^e=-\Delta\psi_j^e$. By induction, $\omega_j^e$ is constant for $0\le j<k$. Denote its value by $a_j$.
Hence
\[
J\nabla\psi_j^e\cdot\nabla\omega_{k-j}^e=0\quad(1\le j\le k),\qquad
\Delta\omega_{k-2}^e=0\quad(k\ge2).
\]
The $k$th-order vorticity equation reduces to
$J\nabla\Psi\cdot\nabla\omega_k^e=0$, so we may again take $\omega_k^e$ to be
constant. We first solve for the harmonic part
\begin{equation}
\label{eq:harmonic}
\Delta\psi_k^{e,h}=0\ \ \text{in }\Om,\qquad
\psi_k^{e,h}(s,0)=-\sigma\psi_{k-1}^p(s,0)\ \ \text{on }\Gamma_i,\quad
0\le i\le m.
\end{equation}
Differentiating along the wall gives the matching condition for the normal
velocity. Taking only the harmonic part for the outer flow at this stage, we
prescribe the wall value of $u_k$ by
\[
u_k(s,0)=g_k(s):=-\sigma\partial_{\rho}\psi_k^{e,h}(s,0).
\]
Harmonic extension and trace estimates yield, for every integer $j\ge0$ and
every sufficiently small $\gamma>0$,
\[
\norm{\psi_k^{e,h}}_{H^{j+2}(\Om)}+\norm{g_k}_{H^j(\pOm)}
\le C_j\norm{\psi_{k-1}^p(\cdot,0)}_{H^{j+2}(\pOm)}
\le C_j\norm{\psi_{k-1}^p}_{j+3,\gamma}.
\]
Adding any $G_k\in\mathcal E$ to $\psi_k^{e,h}$ preserves the spatial constancy of the
vorticity and leaves the normal velocity at the wall unchanged. Denote by
$h_k$ the increment in the Euler tangential velocity due to $G_k$, so that
\begin{equation}
\label{eq:Gk}
G_k=a_k\Psi_*+\sum_{\ell=1}^{m}b_{k\ell}H_\ell,\qquad
h_k=-\sigma\partial_nG_k\ \ \text{on }\pOm .
\end{equation}
For now we include this velocity in $u_k$. Requiring $u_k$ in each layer to
tend to the corresponding $h_k$ at infinity will determine
$a_k,b_{k1},\dots,b_{km}$ simultaneously.

\smallskip
\noindent\textit{Computation of the source terms.} Let $g$ be constant on
$\Gamma_i$ and, for $\rho\le \rho_b$, set
$\tilde g(s,Y)=\sigma\eps^{-1}\bigl(g(s,\eps Y)-g|_{\Gamma_i}\bigr)$. By
\eqref{eq:coords}, the scaled Laplacian is
\begin{equation}
\label{eq:Deps}
D_\eps=\partial_{YY}+\eps(H_{\rho}/H)\partial_Y+\eps^2H^{-2}\partial_{ss}
-\eps^2(H_s/H^3)\partial_s,\qquad H=1-\eps\kappa(s)Y.
\end{equation}
Here $H_{\rho}=-\kappa$ and $H_s=-\eps\kappa_sY$. The corresponding stream function
operator is
\begin{equation}
\label{eq:Veps}
\begin{aligned}
V_\eps(\tilde g)&:=-D_\eps^2\tilde g+H^{-1}(\tilde g_Y\partial_s-\tilde g_s
\partial_Y)D_\eps\tilde g\\
&=\sigma\eps\bigl(-\eps^2\Delta^2g+J\nabla g\cdot\nabla\Delta g\bigr).
\end{aligned}
\end{equation}
This follows directly from $\Delta g=\sigma\eps^{-1}D_\eps\tilde g$. At
$\eps=0$ we have
\[
V_0(\tilde g)=\partial_Y(\tilde g_Y\tilde g_{sY}-\tilde g_s\tilde g_{YY}
-\tilde g_{YYY}).
\]
By \eqref{eq:lead}, $V_0(\psi)=0$ and $V_0'(\psi)\varphi=\partial_YL^p\varphi$,
where
\begin{equation}
\label{eq:Lp}
L^p\varphi=U\varphi_{sY}+V\varphi_{YY}+U_s\varphi_Y-U_Y\varphi_s-\varphi_{YYY}.
\end{equation}
We now substitute the known profiles into \eqref{eq:Veps} by taking
\begin{equation}
\label{eq:g-sub}
g(s,\rho)=\sum_{j=0}^{k-1}\eps^j\bigl[\psi_j^e(s,\rho)+\sigma\eps\psi_j^p(s,\rho/\eps)
\bigr]+\eps^k\psi_k^{e,h}(s,\rho).
\end{equation}
By \eqref{eq:harmonic}, the leading term of $\tilde g$ is
$EY+\psi_0^p(s,Y)-\psi_0^p(s,0)=\psi(s,Y)$. Since the outer vorticity is
constant,
\begin{equation}
\label{eq:DV}
D_\eps\tilde g=-\sigma\sum_{j=0}^{k-1}\eps^{j+1}a_j+\sum_{j=0}^{k-1}\eps^j
D_\eps\psi_j^p,
\qquad
V_\eps(\tilde g)=\bigl[-D_\eps+H^{-1}(\tilde g_Y\partial_s-\tilde g_s
\partial_Y)\bigr]\sum_{j=0}^{k-1}\eps^jD_\eps\psi_j^p .
\end{equation}
Expanding the right-hand side of the second identity in \eqref{eq:DV} at fixed
$(s,Y)$, we define
\[
I_k(s,Y)=\int_Y^\infty\frac{1}{k!}\,\partial_\eps^kV_\eps(\tilde g)(s,y)
\Big|_{\eps=0}\,dy .
\]
Every term contains a derivative of a boundary layer profile. The Taylor
expansions of the outer flow and the geometric coefficients introduce only
polynomial factors in $y$. By product estimates and weighted integral estimates
on the half-line, we obtain, after slightly reducing the decay rate,
\begin{equation}
\label{eq:Ik}
\norm{I_k}_{d,\gamma_k}+\norm{\partial_YI_k}_{d,\gamma_k}\le C_{k,d}\eta .
\end{equation}

\subsection{The linearized Prandtl equations and far-field matching}

Set $\varphi(s,Y)=\int_0^Yu_k(s,y)\,dy$. Replacing $\tilde g$ by
$\tilde g+\eps^k\varphi$ gives $\partial_Y(L^p\varphi-I_k)$ as the coefficient
of $\eps^k$ in $V_\eps$. Setting this coefficient equal to zero and using the
far-field condition to determine the constant of integration, we obtain
\begin{equation}
\label{eq:lin-Prandtl}
\begin{gathered}
U\partial_su_k+V\partial_Yu_k+U_su_k-U_Y\partial_s\varphi-\partial_{YY}u_k
=(Eh_k)'+I_k(s,Y),\\
u_k(s,0)=g_k(s),\qquad \lim_{Y\to\infty}u_k(s,Y)=h_k(s).
\end{gathered}
\end{equation}
Here $I_k,g_k$ are known and the unknowns are $u_k$ and $G_k$. By
\eqref{eq:Gk}, $G_k$ determines $h_k$. The term $(Eh_k)'$ is the limit of the
left-hand side as $Y\to\infty$.

\begin{lemma}
\label{lem:lin-Prandtl}
Fix an integer $j\ge3$. Assume that the lower-order profiles are sufficiently
regular and that $\eta$ is sufficiently small. Then for some $\gamma>0$ the
system \eqref{eq:lin-Prandtl} has a unique periodic solution $(u_k,G_k)$ in the
class $\norm{u_k-h_k}_{j,\gamma}<\infty$, and
\[
|G_k|+\norm{u_k-h_k}_{j,\gamma}\le C_{k,j}\eta .
\]
\end{lemma}

\begin{proof}
\textit{A particular solution.} Throughout the proof we fix $k$ and write
$u,h,I,g$ for $u_k,h_k,I_k,g_k$. We first take $G_k=0$ and relax the far-field
condition to find a particular solution $u_0$. With
$\varphi_0(s,Y)=\int_0^Yu_0(s,y)\,dy$, we have
\begin{equation}
\label{eq:Lp-phi0}
L^p\varphi_0=I,\qquad u_0(s,0)=g(s).
\end{equation}
In the coordinates $(l,\xi)=(s,\psi(s,Y))$, set, for any $\varphi$,
\begin{equation}
\label{eq:wP}
w=U\varphi_Y-U_Y\varphi,\qquad
P=\partial_l-U\partial_{\xi\xi}-\frac{U_{YY}}{U^2}.
\end{equation}
Since $\partial_l=\partial_s+(V/U)\partial_Y$ and $\partial_\xi=U^{-1}
\partial_Y$, we have
\[
\begin{aligned}
w_l&=U\varphi_{sY}+V\varphi_{YY}+U_s\varphi_Y-U_Y\varphi_s
-\frac{UU_{sY}+VU_{YY}}{U}\varphi,\qquad w_\xi=\varphi_{YY}-\frac{U_{YY}}{U}\varphi,\\
Uw_{\xi\xi}+\frac{U_{YY}}{U^2}w&=\varphi_{YYY}-\frac{U_{YYY}}{U}\varphi .
\end{aligned}
\]
Differentiating \eqref{eq:lead} gives $UU_{sY}+VU_{YY}=U_{YYY}$. Thus
\begin{equation}
\label{eq:LpP}
L^p\varphi=P(U\varphi_Y-U_Y\varphi).
\end{equation}
Taking $\varphi=\varphi_0$, we reduce \eqref{eq:Lp-phi0} to
\begin{equation}
\label{eq:Pw}
Pw=I,\qquad w(l,0)=(e+\eta f)g .
\end{equation}
If the lower-order profiles are sufficiently regular and $\gamma>0$ is
sufficiently small, then $\norm{I}_{d,\gamma}+\norm{g}_{H^{d+1}}\le
C_{k,d}\eta$ in $(l,\xi)$. For $z=c+\tilde z$ with $c\in\R$,
Proposition~\ref{prop:Q} gives
\[
\norm{(U-e)z_{\xi\xi}+\frac{U_{YY}}{U^2}z}_{d,\gamma}
\le C_d\eta\bigl(|c|+\norm{\tilde z}_{d+1,\gamma}\bigr).
\]
We allow $w$ to tend to a constant at infinity. By this estimate and
Lemma~\ref{lem:half-line}, the contraction mapping principle gives a unique
solution of \eqref{eq:Pw} for $\eta$ sufficiently small. Writing
$d_i=\lim_{\xi\to\infty}w(l,\xi)$, we obtain
\[
|d_i|+\norm{w-d_i}_{d+1,\gamma}\le C_{k,d}\eta .
\]
By \eqref{eq:wP}, $U^2\partial_Y(\varphi_0/U)=w$. Since $\varphi_0(s,0)=0$,
\begin{equation}
\label{eq:u0}
u_0=\frac{w}{U}+U_Y\int_0^Y\frac{w}{U^2}(s,y)\,dy
\longrightarrow\frac{d_i}{E_i(s)}\qquad(Y\to\infty).
\end{equation}
The integral grows at most linearly and $U_Y$ decays exponentially. Taking $d$
sufficiently large and $\gamma>0$ sufficiently small, we obtain
$\norm{u_0-d_i/E_i}_{j,\gamma}\le C_{k,j}\eta$.

\smallskip
\noindent\textit{Variations of the leading-order Euler flow.} As in
Section~\ref{sec:leading-prandtl}, we temporarily drop the condition
$U_i(s,\infty)=E_i(s)$. Keeping the wall velocity and $(s,Y)$ fixed, we
differentiate separately with respect to $a,b_1,\dots,b_m$ and then evaluate
at $\Psi=\Psi(\eta)$. This gives
\[
\begin{aligned}
\partial_aU_i&=\frac{d}{dt}U_i(\Psi+t\Psi_*,\eta)\Big|_{t=0},\qquad&\quad \partial_aE_i&=-\sigma_i\partial_n\Psi_*,\\
\partial_{b_\ell}U_i&=\frac{d}{dt}U_i(\Psi+tH_\ell,\eta)\Big|_{t=0},\qquad&\quad\partial_{b_\ell}E_i&=-\sigma_i\partial_nH_\ell .
\end{aligned}
\]
For $\lambda\in\{a,b_1,\dots,b_m\}$, differentiating the equations and the wall
conditions in \eqref{eq:lead} with respect to $\lambda$ gives
\begin{equation}
\label{eq:dlambda}
L^p(\partial_\lambda\psi)=(E\partial_\lambda E)',\qquad
\partial_\lambda U(s,0)=0,\qquad
\partial_\lambda\psi(s,Y)=\int_0^Y\partial_\lambda U(s,y)\,dy .
\end{equation}
These parameter derivatives are independent of $k$. In view of
\eqref{eq:Gk}, \eqref{eq:Lp-phi0} and \eqref{eq:dlambda}, we set
\begin{equation}
\label{eq:u-h}
u=u_0+a_k\partial_aU+\sum_{\ell=1}^{m}b_{k\ell}\partial_{b_\ell}U,\qquad
h=a_k\partial_aE+\sum_{\ell=1}^{m}b_{k\ell}\partial_{b_\ell}E,
\end{equation}
which satisfies both the equation and the wall condition in
\eqref{eq:lin-Prandtl}.

\smallskip
\noindent\textit{Determination of $a_k,b_{k1},\dots,b_{km}$ by far-field
matching.} Differentiate \eqref{eq:F} and evaluate at $\Psi=\Psi(\eta)$. By
\eqref{eq:U-E-est} and $U_i(s,\infty)=E_i(s)$, we have
\[
\partial_\lambda F_i=2E_i(s)\bigl(\partial_\lambda U_i(s,\infty)-
\partial_\lambda E_i(s)\bigr).
\]
Subtracting the two identities in \eqref{eq:u-h} and using \eqref{eq:u0}
gives, on $\Gamma_i$,
\[
2E_i(s)\lim_{Y\to\infty}\bigl(u(s,Y)-h(s)\bigr)
=2d_i+a_k\partial_aF_i+\sum_{\ell=1}^{m}b_{k\ell}\partial_{b_\ell}F_i .
\]
Setting the right-hand side equal to zero gives a linear system with one row
for each boundary component and one column for each Euler parameter,
\begin{equation}
\label{eq:matrix}
\begin{pmatrix}
\partial_aF_0&\partial_{b_1}F_0&\cdots&\partial_{b_m}F_0\\
\partial_aF_1&\partial_{b_1}F_1&\cdots&\partial_{b_m}F_1\\
\vdots&\vdots&\ddots&\vdots\\
\partial_aF_m&\partial_{b_1}F_m&\cdots&\partial_{b_m}F_m
\end{pmatrix}
\begin{pmatrix}a_k\\b_{k1}\\\vdots\\b_{km}\end{pmatrix}
=-2\begin{pmatrix}d_0\\d_1\\\vdots\\d_m\end{pmatrix}.
\end{equation}
The coefficient matrix is precisely $D_\Psi F(\Psi(\eta),\eta)$, independent
of $k$. By \eqref{eq:G-bound}, $G_k$ is uniquely determined and
\[
|G_k|\le C\sum_{i=0}^{m}|d_i|\le C_{k,j}\eta .
\]
Substituting into \eqref{eq:u-h}, we obtain the desired estimate from the
cancellation of the far-field terms and \eqref{eq:U-E-est}.

Conversely, given any solution $u$ satisfying the matching conditions,
subtract the parameter derivative terms in the first identity of
\eqref{eq:u-h}. The resulting function solves \eqref{eq:Lp-phi0} and approaches
its far-field limit exponentially. By the derivative formula for \eqref{eq:F},
the product of this limit and $E_i$ is constant. After subtraction of this
constant, the corresponding $w$ has finite $\norm{\cdot}_{1,\gamma'}$ norm for
a slightly smaller weight exponent $\gamma'$. Uniqueness for \eqref{eq:Pw} with
$d=0$ and \eqref{eq:u0} show that the resulting velocity must be $u_0$.
Uniqueness then follows from the invertibility of the matrix in
\eqref{eq:matrix}.
\end{proof}

\noindent\textit{Incorporation of the far-field velocity into the Euler flow.}
For the solution given by Lemma~\ref{lem:lin-Prandtl}, set
\begin{equation}
\label{eq:psik}
\psi_k^e=\psi_k^{e,h}+G_k,\qquad
\psi_k^p(s,Y)=-\int_Y^\infty\bigl(u_k(s,y)-h_k(s)\bigr)\,dy .
\end{equation}
Then $|G_k|+\norm{\psi_k^p}_{j,\gamma}\le C_{k,j}\eta$. The outer tangential
velocity at the wall increases by $h_k$ and the boundary layer velocity
decreases by the same amount, leaving the total wall velocity unchanged. Also,
\[
\varphi(s,Y)=h_k(s)Y+\psi_k^p(s,Y)-\psi_k^p(s,0).
\]
Indeed,
\[
\frac{\sigma}{\eps}\bigl(G_k(s,\eps Y)-G_k|_{\Gamma_i}\bigr)
=h_k(s)Y+O(\eps Y^2),\qquad
\sigma\psi_{k+1}^{e,h}(s,0)=-\psi_k^p(s,0).
\]
Thus, in passing from order $k$ to order $k+1$ in \eqref{eq:g-sub}, the
increment in $\tilde g$ at fixed $(s,Y)$ is
\[
\eps^k\bigl[h_kY+\psi_k^p(s,Y)-\psi_k^p(s,0)\bigr]+O(\eps^{k+1}\langle
Y\rangle^2)=\eps^k\varphi+O(\eps^{k+1}\langle Y\rangle^2).
\]
The identity $-\Delta\psi_k^e=a_k$ also gives the pressure correction. Indeed,
if $\Delta g$ is constant in space, then
\[
\bigl((J\nabla g)\cdot\nabla\bigr)J\nabla g
=\nabla\bigl(|\nabla g|^2/2-g\Delta g\bigr),\qquad
p^e=g\Delta g-|\nabla g|^2/2 .
\]
Adding $G_k$ to $\psi_k^{e,h}$ changes the $k$th-order wall pressure by
\[
\delta p_k^e|_{\Gamma_i}=-a_k\Psi|_{\Gamma_i}-a_0G_k|_{\Gamma_i}-Eh_k .
\]
The first two terms are constant on each boundary component. Thus
$-\partial_s\delta p_k^e=(Eh_k)'$, in agreement with the constant of
integration in \eqref{eq:lin-Prandtl}.

\subsection{Truncation and residual estimates}

\begin{proposition}
\label{prop:residual}
For any fixed integer $K\ge2$ and all sufficiently small $\eta$, there exist
profiles as above such that the approximate solution
\begin{equation}
\label{eq:approx}
\Psi_K^e=\sum_{k=0}^{K}\eps^k\psi_k^e,\qquad
\Psi^a=\Psi_K^e+\sigma\chi_b(\rho)\sum_{k=0}^{K}\eps^{k+1}\psi_k^p(s,Y),\qquad
U^a=J\nabla\Psi^a
\end{equation}
satisfies $U^a|_{\pOm}=(e+\eta f)\tau$. Here $\Psi_K^e$ is the sum of the outer
profiles and $\Psi^a=\Psi_K^e$ outside the boundary collars. The residual in the
stream function equation
\begin{equation}
\label{eq:residual}
R_\Psi=-\eps^2\Delta^2\Psi^a+U^a\cdot\nabla\Delta\Psi^a
\end{equation}
is supported in $\{\rho\le2\rho_b\}$ and satisfies, for some $c>0$,
\begin{equation}
\label{eq:residual-est}
|R_\Psi(s,\rho)|\le C_K\eta\eps^{K-1}e^{-c\rho/\eps}.
\end{equation}
\end{proposition}

\begin{proof}
Apply the preceding construction successively for $k=1,\dots,K-1$. Finally,
solve \eqref{eq:harmonic} for $\psi_K^{e,h}$ and take
$\psi_K^e=\psi_K^{e,h}$, $G_K=0$, $a_K=0$ and
$\psi_K^p(s,Y)=-\sigma\partial_{\rho}\psi_K^e(s,0)\,Ye^{-Y}$. Since
$\psi_K^p(s,0)=0$, \eqref{eq:harmonic} gives
\[
\Psi^a|_{\Gamma_i}=\Psi|_{\Gamma_i}+\sum_{k=1}^{K-1}\eps^kG_k|_{\Gamma_i}
=\mathrm{constant}.
\]
The leading term of the tangential wall velocity is
$E+\partial_Y\psi_0^p(s,0)=e+\eta f$, and the coefficient
$\sigma\partial_{\rho}\psi_k^e(s,0)+\partial_Y\psi_k^p(s,0)$ vanishes for
$1\le k\le K$. For fixed $K$, we work backwards from order $K$ to determine
the number of derivatives needed at each step and choose $d$ in
Proposition~\ref{prop:Q} accordingly. We may decrease $\gamma$ at each step.
Since there are only finitely many steps, the final exponent remains positive,
and we can choose $\eta$ small enough for all estimates to hold
simultaneously.

For $\rho\le \rho_b$ take $g=\Psi^a$. Since $\Delta\Psi_K^e$ is constant in space, the
second identity in \eqref{eq:DV} holds with the upper limit of summation
replaced by $K$ and the left-hand side equal to $\sigma\eps R_\Psi$. At fixed
$(s,Y)$, the identity
\[
\frac{\psi_0^e(s,\eps Y)-\psi_0^e|_{\Gamma_i}}{\eps}
=Y\int_0^1\partial_{\rho}\psi_0^e(s,h\eps Y)\,dh
\]
shows that each differentiation of the outer flow and geometric coefficients
with respect to $\eps$ introduces at most polynomial growth in $Y$. By
\eqref{eq:DV}, every term contains an exponentially decaying boundary layer
factor. By \eqref{eq:lin-Prandtl}, $\partial_YL^p\varphi=\partial_YI_k$, which
cancels the $k$th-order coefficient of the known part. Together with
$V_0(\psi)=0$, this shows that all coefficients of $\eps^0,\dots,\eps^{K-1}$
vanish. Taylor's formula therefore yields
\[
|\eps R_\Psi(s,\eps Y)|\le C_K\eta\,\eps^K(1+Y)^{M_K}e^{-\gamma_KY}.
\]
For $\rho_b<\rho<2\rho_b$, every additional term arising from the cutoff contains the
factor $e^{-\gamma_K\rho/\eps}$. Decreasing the decay rate absorbs
$(1+Y)^{M_K}$ and the finitely many negative powers of $\eps$ in the
transition region. For $\rho\ge2\rho_b$ only the outer flow remains, so
$R_\Psi=0$. This proves \eqref{eq:residual-est}.
\end{proof}

In what follows we fix $K\ge13$ and set $a^\eps=\sum_{i=0}^{K}\eps^ia_i$. By
\eqref{eq:approx} we also have
\begin{equation}
\label{eq:Psi-a-Psi}
\norm{\Psi_K^e-\Psi}_{C^{12}(\bar\Om)}+\norm{\Psi^a-\Psi}_{\infty}\le
C_K\eta\eps,\qquad
\norm{\nabla(\Psi^a-\Psi)}_{\infty}\le C_K\eta .
\end{equation}
More generally, for the finitely many pairs $p,q$ used below, we have
throughout each fixed boundary collar
\begin{equation}
\label{eq:deriv-est}
|\partial_s^p\partial_{\rho}^q(\Psi^a-\Psi_K^e)(s,\rho)|\le
C_{K,p,q}\eta\,\eps^{1-q}e^{-c\rho/\eps},\qquad
|a^\eps-a_0|\le C_K\eta\eps .
\end{equation}
Each normal derivative $\partial_{\rho}$ acting on a profile gives $\eps^{-1}
\partial_Y$. Terms with derivatives of the cutoff are supported in $\rho\ge \rho_b$
and can be estimated by decreasing $c$.

In particular, since $\Delta\Psi_K^e$ is constant in space, for every
$K_0\Subset\Om$,
\[
\norm{\nabla\Delta\Psi^a}_{L^\infty(K_0)}\le
C_{K_0}\eta\eps^{-2}e^{-c_{K_0}/\eps}=o(\eps^2).
\]
Thus the vorticity coupling term in the linearized vorticity equation still
tends to zero in the interior after division by the viscosity.

\section{Linear stability estimates}
\label{sec:linear}

We linearize about the approximate solution constructed in
Section~\ref{sec:construction}. Set
\[
U^e=J\nabla\Psi,\qquad U^a=J\nabla\Psi^a,\qquad
T=U^e\cdot\nabla,\qquad T^a=U^a\cdot\nabla .
\]
Let $\omega^a=\curl U^a=-\Delta\Psi^a$. By \eqref{eq:residual},
\begin{equation}
\label{eq:omega-a}
T^a\omega^a-\eps^2\Delta\omega^a=-R_\Psi .
\end{equation}
The linearized velocity equations are
\begin{equation}
\label{eq:linear-vel}
\begin{cases}
-\eps^2\Delta v+(U^a\cdot\nabla)v+(v\cdot\nabla)U^a+\nabla\pi=g,\qquad
\nabla\cdot v=0\ \ \text{in }\Om,\\
v=0\ \ \text{on }\pOm .
\end{cases}
\end{equation}
Suppose that $v\in H^2(\Om)$, $\pi\in H^1(\Om)$ and $g\in L^2(\Om)$. Write
$v=J\nabla\Phi$ and $q=\Delta\Phi=-\curl v$. Then $\Phi\in H^3(\Om)$ and
\[
\Phi|_{\Gamma_0}=0,\qquad \Phi|_{\Gamma_i}=c_i\in\R\quad(1\le i\le m),\qquad
\partial_n\Phi|_{\pOm}=0 .
\]
Applying $-\curl$ to the momentum equation gives
\begin{equation}
\label{eq:linear-curl}
L_\eps\Phi:=-\eps^2\Delta q+T^aq-v\cdot\nabla\omega^a=R,\qquad
R=-\curl g .
\end{equation}
We write $\norm{\cdot}_2=\norm{\cdot}_{L^2(\Om)}$ and set
\begin{equation}
\label{eq:NDZF}
N=\norm{\nabla\Phi}_2,\qquad \mathcal D=\eps\norm{q}_2,\qquad
Z=\norm{\nabla(T\Phi)}_2,\qquad F=\norm{g}_2 .
\end{equation}
For $h\in H_0^1(\Om)$, we have
$\ip{R,h}=-\int_\Om g\cdot J\nabla h$, whence
$|\ip{R,h}|\le F\norm{\nabla h}_2$.

We also need test functions $h\in H^2(\Om)$ that are constant on each
$\Gamma_i$, with possibly different constants on different components. Using
the identity
\[
(U^a\cdot\nabla)v+(v\cdot\nabla)U^a
=\nabla(U^a\cdot v)-q\nabla\Psi^a+\omega^a\nabla\Phi,
\]
we test \eqref{eq:linear-vel} against $J\nabla h$ to obtain
\begin{equation}
\label{eq:weak}
\int_\Om g\cdot J\nabla h
=-\eps^2\int_\Om\nabla q\cdot\nabla h+\int_\Om q\,T^ah-\int_\Om\omega^a\,
v\cdot\nabla h .
\end{equation}
Both gradient terms, including the pressure gradient, drop out since
$J\nabla h$ is divergence free and tangent to the boundary. For
$h\in H_0^1\cap H^2$, this identity is equivalent to testing
\eqref{eq:linear-curl} against $-h$. Taking $h=H_1,\dots,H_m$ recovers
precisely the $m$ conditions lost upon taking the curl.

To see this, move $g$ to the left in the first equation of
\eqref{eq:linear-vel} and denote the sum of all terms except $\nabla\pi$ by
$w$. The Helmholtz decomposition gives $w=\nabla p+J\nabla h$, where
$h\in H^1(\Om)$ is constant on each boundary component. Indeed, the
divergence-free component is tangent to the boundary, so its extension by zero
to the plane is still divergence free. Its stream function is constant in each
hole and in the exterior of $\Gamma_0$. By \eqref{eq:linear-curl},
$\curl w=-\Delta h=0$. Thus $h-h|_{\Gamma_0}$ is a linear combination of
$H_1,\dots,H_m$. The $m$ conditions above now yield
\[
\norm{\nabla h}_2^2=\int_\Om w\cdot J\nabla h=0 .
\]
Hence $w=\nabla p$, and taking $\pi=-p$ gives \eqref{eq:linear-vel}.

\begin{lemma}
\label{lem:compactness}
Let $\Psi^a$ be given by \eqref{eq:approx}. There exist $\eta_*,\eps_*,C>0$
such that, for $0\le\eta\le\eta_*$ and $0<\eps\le\eps_*$, every solution of
\eqref{eq:linear-vel} satisfies
\begin{equation}
\label{eq:compactness}
\norm{\nabla\Phi}_2\le C\eps^{-2}\norm{g}_2 .
\end{equation}
\end{lemma}

We defer the proof to Section~\ref{sec:compactness}. The following example
shows why \eqref{eq:linear-curl} alone does not suffice. In the annulus
$R_-<r<R_+$, take $\eta=0$ and $U^a=(Ar+B/r)e_\theta$. Let
\[
v=w(r)e_\theta,\qquad w(r)=\tfrac12r\log r+C_1r+C_2/r,\qquad w(R_\pm)=0.
\]
The two boundary conditions determine $C_1,C_2$ uniquely. Then $v=J\nabla\Phi$
with $\Phi(r)=\int_r^{R_+}w(s)\,ds$, and
\[
\Delta v=(w''+w'/r-w/r^2)e_\theta=e_\theta/r,\qquad
q=-\log r-\tfrac12-2C_1 .
\]
Since $\Delta q=T^aq=0$ and $\nabla\omega^a=0$, we have $L_\eps\Phi=0$. Both
convection terms are radial, whereas the circulation of the viscous term
around any concentric circle is $-2\pi\eps^2$. No single-valued pressure can
cancel this circulation. Thus $v$ does not solve \eqref{eq:linear-vel} with
$g=0$.

\subsection{The basic energy estimate}

\begin{lemma}
\label{lem:energy}
If $(v,\pi)$ solves \eqref{eq:linear-vel}, then
\begin{equation}
\label{eq:energy}
\mathcal D^2\le CN^2+C\eta N(N+Z)+FN,
\end{equation}
\begin{equation}
\label{eq:D-correction}
\norm{[D(U^a-U^e)]^T\nabla\Phi}_2\le C\eta(N+Z).
\end{equation}
\end{lemma}

\begin{proof}
Take $h=\Phi$ in \eqref{eq:weak}. Since $\partial_n\Phi=0$ and
$v\cdot\nabla\Phi=0$,
\[
-\eps^2\int_\Om\nabla q\cdot\nabla\Phi=\mathcal D^2,\qquad
\mathcal D^2=\int_\Om g\cdot v-\int_\Om q\,T^a\Phi .
\]
As $U^a$ is divergence free and tangent to the boundary,
\[
-\int_\Om q\,T^a\Phi=\int_\Om\nabla\Phi\cdot\nabla(T^a\Phi)
=\sum_{i,k=1}^{2}\int_\Om\partial_i\Phi\,\partial_i(U^a)_k\,\partial_k\Phi
+\frac12\underbrace{\int_\Om T^a(|\nabla\Phi|^2)}_{=0}.
\]
With the convention $(Du)_{ki}=\partial_iu_k$, we obtain
\begin{equation}
\label{eq:D2-decomp}
\mathcal D^2=\underbrace{\int_\Om(\nabla\Phi)^TDU^e\nabla\Phi}_{I_1}
+\underbrace{\int_\Om(\nabla\Phi)^TD(U^a-U^e)\nabla\Phi}_{I_2}
+\int_\Om g\cdot v .
\end{equation}

\noindent\textit{1. The leading-order Euler term $I_1$.} Write
$S=\bigl(DU^e+(DU^e)^T\bigr)/2$. Since $\Psi$ is uniformly bounded in the
finite-dimensional space $\mathcal E$,
\[
|I_1|=\Bigl|\int_\Om(\nabla\Phi)^TS\nabla\Phi\Bigr|
\le\norm{D^2\Psi}_\infty N^2\le CN^2 .
\]
This term depends only on the leading-order Euler flow. In general the
coefficient of $N^2$ need not be small even when $\eta=0$.

\smallskip
\noindent\textit{2. The correction term $I_2$.} In each boundary collar
$0<\rho<\rho_b$,
\[
U^a-U^e=\sigma\bigl[\partial_{\rho}(\Psi^a-\Psi)\tau-H^{-1}\partial_s(\Psi^a-\Psi)
\nnin\bigr].
\]
We separate the normal derivative of the tangential velocity. By
\eqref{eq:Psi-a-Psi} and \eqref{eq:deriv-est},
\[
D(U^a-U^e)=\sigma\partial_{\rho\rho}(\Psi^a-\Psi_K^e)\tau\nnin^T+O(\eta),\qquad
|\partial_{\rho\rho}(\Psi^a-\Psi_K^e)|\le C\eta\eps^{-1}e^{-c\rho/\eps}\le C\eta/\rho .
\]
Outside these collars, $|D(U^a-U^e)|\le C\eta\eps$. Hence
\[
I_2=\int_{\{\rho<\rho_b\}}\sigma\Phi_{\rho}\,\partial_{\rho\rho}(\Psi^a-\Psi_K^e)\,(\tau\cdot
\nabla\Phi)\,dx+O(\eta N^2).
\]
Since $U^e(s,0)=E(s)\tau$, we have $U^e\cdot\tau\ge c_*>0$ and
$U^e\cdot\nnin=O(\rho)$ for $\rho_b$ sufficiently small. As $T\Phi|_{\rho=0}=0$,
Hardy's inequality gives
\[
\norm{\frac{\tau\cdot\nabla\Phi}{\rho}}_{L^2(\rho<\rho_b)}
=\norm{\frac{T\Phi-(U^e\cdot\nnin)\Phi_{\rho}}{\rho(U^e\cdot\tau)}}_{L^2(\rho<\rho_b)}
\le C\Bigl(\norm{\frac{T\Phi}{\rho}}_{L^2(\rho<\rho_b)}+N\Bigr)\le C(Z+N).
\]
It follows that
\[
|I_2|\le C\eta\norm{\Phi_{\rho}}_{L^2(\rho<\rho_b)}
\norm{\frac{\tau\cdot\nabla\Phi}{\rho}}_{L^2(\rho<\rho_b)}+C\eta N^2
\le C\eta N(N+Z).
\]
Since $(\tau\nnin^T)^T\nabla\Phi=(\tau\cdot\nabla\Phi)\nnin$, the same argument
proves \eqref{eq:D-correction}. Substituting the bounds for $I_1,I_2$ and
$\bigl|\int_\Om g\cdot v\bigr|\le FN$ into \eqref{eq:D2-decomp} gives
\eqref{eq:energy}.
\end{proof}

\subsection{The positivity estimate}

In the basic energy estimate, the contribution of the normal derivative of the
tangential velocity is bounded by $C\eta N(N+Z)$. To obtain $Z^2$, we test the
transport term against $-T\Phi$ and write $Tq$ as $\Delta(T\Phi)$ minus the
commutator.

\begin{lemma}
\label{lem:positivity}
Let $(v,\pi)$ solve \eqref{eq:linear-vel}. For $\eta_*$ sufficiently small,
\begin{equation}
\label{eq:Z-bound}
Z\le C(\mathcal D+N+F).
\end{equation}
\end{lemma}

\begin{proof}
By \eqref{eq:linear-curl},
\[
\underbrace{-\int_\Om(Tq)\,T\Phi}_{J_1}
+\underbrace{\eps^2\ip{\Delta q,T\Phi}}_{J_2}
=\underbrace{\ip{(T^a-T)q-v\cdot\nabla\omega^a,T\Phi}}_{J_3}
-\ip{R,T\Phi}.
\]

\noindent\textit{1. The Euler transport term $J_1$.} Write
$S:D^2\Phi=\sum_{i,k=1}^{2}S_{ik}\partial_i\partial_k\Phi$. Since
$\Delta U^e=J\nabla\Delta\Psi=0$,
\[
\Delta(T\Phi)-Tq=2S:D^2\Phi=2\nabla\cdot\bigl((DU^e)^T\nabla\Phi\bigr).
\]
Integrating by parts and using $T\Phi|_{\pOm}=0$, we obtain
\begin{equation}
\label{eq:J1}
J_1=Z^2-2\int_\Om(DU^e)^T\nabla\Phi\cdot\nabla(T\Phi)
\ge Z^2-2\norm{DU^e}_\infty NZ .
\end{equation}

\smallskip
\noindent\textit{2. The viscous term $J_2$.} Since $\nabla\Phi|_{\pOm}=0$ and
$U^e$ is tangent to the boundary,
\[
T\Phi=0,\qquad \nabla(T\Phi)=T(\nabla\Phi)+(DU^e)^T\nabla\Phi=0
\ \ \text{on }\pOm .
\]
Integrating by parts twice and using $\int_\Om q\,Tq=0$, we obtain
\[
J_2=\eps^2\int_\Om q\,\Delta(T\Phi)
=\eps^2\int_\Om q\,(Tq+2S:D^2\Phi)
=2\eps^2\int_\Om q\,S:D^2\Phi .
\]
The identity $\int_\Om\Phi_{12}^2=\int_\Om\Phi_{11}\Phi_{22}$ gives
$\norm{\nabla v}_2=\norm{D^2\Phi}_2=\norm{q}_2$. Thus
\[
|J_2|\le C\eps^2\norm{q}_2\norm{D^2\Phi}_2=C\mathcal D^2 .
\]

\smallskip
\noindent\textit{3. The transport correction and vorticity coupling in
$J_3$.} Since $\Delta(U^a-U^e)=-J\nabla\omega^a$,
\[
(T^a-T)q-v\cdot\nabla\omega^a
=(U^a-U^e)\cdot\nabla q-\Delta(U^a-U^e)\cdot\nabla\Phi
=\nabla\cdot\bigl(D^2\Phi\,(U^a-U^e)-[D(U^a-U^e)]^T\nabla\Phi\bigr).
\]
In each boundary collar, \eqref{eq:Psi-a-Psi} and \eqref{eq:deriv-est} give
\[
|(U^a-U^e)\cdot\tau|\le C\eta(e^{-c\rho/\eps}+\eps),\qquad
|(U^a-U^e)\cdot\nnin|\le C\eta\eps .
\]
Using $D^2\Phi\,U^e=\nabla(T\Phi)-(DU^e)^T\nabla\Phi$, we obtain
\[
|D^2\Phi\,\tau|\le C\bigl(|\nabla(T\Phi)|+|\nabla\Phi|+\rho|D^2\Phi|\bigr),
\]
\[
|D^2\Phi\,(U^a-U^e)|\le C\eta\bigl(|\nabla(T\Phi)|+|\nabla\Phi|+
\eps|D^2\Phi|\bigr),
\]
where we used $U^e\cdot\nnin=O(\rho)$ and $\rho e^{-c\rho/\eps}\le C\eps$. Outside the
collars, $|U^a-U^e|\le C\eta\eps$. Since
$\eps\norm{D^2\Phi}_2=\mathcal D$, these bounds and \eqref{eq:D-correction} imply
\begin{equation}
\label{eq:J3-est}
\norm{D^2\Phi\,(U^a-U^e)}_2+\norm{[D(U^a-U^e)]^T\nabla\Phi}_2
\le C\eta(N+\mathcal D+Z).
\end{equation}
Integration by parts gives
\[
J_3=-\int_\Om\bigl[D^2\Phi\,(U^a-U^e)-[D(U^a-U^e)]^T\nabla\Phi\bigr]
\cdot\nabla(T\Phi),
\]
\[
|J_3|\le C\eta(N+\mathcal D+Z)\norm{\nabla(T\Phi)}_2=C\eta(N+\mathcal D+Z)Z .
\]
Combining \eqref{eq:J1} with the bounds for $J_2,J_3$ and
$|\ip{R,T\Phi}|\le FZ$, we have
\[
Z^2\le2\norm{DU^e}_\infty NZ+C\mathcal D^2+C\eta(N+\mathcal D+Z)Z+FZ
\le\bigl(\tfrac12+C\eta\bigr)Z^2+C(\mathcal D^2+N^2+F^2).
\]
Choosing $C\eta_*\le1/4$ yields \eqref{eq:Z-bound}.
\end{proof}

\subsection{Linear stability from the energy and positivity estimates}

Lemmas~\ref{lem:energy} and \ref{lem:positivity} give
\[
\mathcal D^2\le CN^2+C\eta N(\mathcal D+N+F)+FN\le\tfrac12\mathcal D^2+C(N^2+F^2).
\]
Applying \eqref{eq:Z-bound} once more, we obtain
\begin{equation}
\label{eq:DZ}
\mathcal D+Z\le C(N+F).
\end{equation}

\begin{proposition}
\label{prop:linear-stability}
Let $(v,\pi)$ solve \eqref{eq:linear-vel}. For $\eta_*,\eps_*$ sufficiently
small,
\begin{equation}
\label{eq:prop-linear}
\norm{\nabla\Phi}_2+\eps\norm{\Delta\Phi}_2+\norm{\nabla(T\Phi)}_2
\le C\eps^{-2}\norm{g}_2 .
\end{equation}
\end{proposition}

\begin{proof}
Substituting \eqref{eq:compactness} into \eqref{eq:DZ} yields
$N+\mathcal D+Z\le C(N+F)\le C\eps^{-2}F$.
\end{proof}

\section{The nonlinear remainder and proof of the main theorem}
\label{sec:nonlinear}

\subsection{The equation for the velocity remainder}

By Proposition~\ref{prop:residual}, $R_\Psi$ is supported in the boundary collars. In
the collar of $\Gamma_i$, set
\[
R_U(s,\rho)=\frac{\sigma\tau(s)}{H(s,\rho)}\int_{\rho}^{2\rho_b}H(s,y)R_\Psi(s,y)\,dy,
\qquad 0\le \rho\le2\rho_b,
\]
and extend $R_U$ by zero outside the collars. Since
$\curl(u\tau)=-\sigma H^{-1}\partial_{\rho}(Hu)$, we have
\begin{equation}
\label{eq:RU}
\curl R_U=R_\Psi,\qquad
|R_U(s,\rho)|\le C_K\eta\eps^{K}e^{-c\rho/\eps},\qquad
\norm{R_U}_2\le C_K\eta\eps^{K+1/2}.
\end{equation}
Fix $x_0\in\Om$ and set
\[
p^a(x)=\int_{x_0}^{x}\bigl[\eps^2\Delta U^a-(U^a\cdot\nabla)U^a-R_U\bigr]
\cdot dy .
\]
By \eqref{eq:residual} and \eqref{eq:RU}, the curl of the integrand is
$R_\Psi-R_\Psi=0$. In $2\rho_b<\rho<3\rho_b$, we have $R_U=0$, $U^a=J\nabla\Psi_K^e$ and
$-\Delta\Psi_K^e=a^\eps$. Thus the integrand equals
\[
-\nabla\bigl(|\nabla\Psi_K^e|^2/2+a^\eps\Psi_K^e\bigr),
\]
whose integral along the closed curve $\rho=5\rho_b/2$ vanishes. Green's theorem in
the region between this curve and $\Gamma_i$ gives the same conclusion on
$\Gamma_i$. As in the construction of the stream function, the integral around
any closed polygonal path vanishes. Hence $p^a$ is independent of the path and
\[
-\eps^2\Delta U^a+(U^a\cdot\nabla)U^a+\nabla p^a=-R_U .
\]
Write $U^\eps=U^a+v$ and $p^\eps=p^a+\pi$. By \eqref{eq:NS} and
\eqref{eq:approx},
\begin{equation}
\label{eq:nonlinear}
\begin{cases}
-\eps^2\Delta v+(U^a\cdot\nabla)v+(v\cdot\nabla)U^a+\nabla\pi
=R_U-(v\cdot\nabla)v\ \ \text{in }\Om,\\
\nabla\cdot v=0\ \ \text{in }\Om,\qquad v=0\ \ \text{on }\pOm .
\end{cases}
\end{equation}

\subsection{Solvability of the linearized velocity equations}

Following \cite[Section 4]{FGLT1}, we use the space and weighted norm
\[
V=\{v\in H^2(\Om;\R^2)\cap H_0^1(\Om;\R^2):\nabla\cdot v=0\},\qquad
\norm{v}_{Y_\eps}=\eps\norm{\nabla v}_2+\eps^3\norm{D^2v}_2 .
\]
We normalize the pressure by $\int_\Om\pi=0$.

\begin{lemma}
\label{lem:solvability}
Let the parameters be as in Proposition~\ref{prop:linear-stability}. For
every $g\in L^2(\Om;\R^2)$, the system \eqref{eq:linear-vel} admits a unique
solution $(v,\pi)\in V\times H^1(\Om)$, which satisfies
\begin{equation}
\label{eq:solvability-est}
\norm{v}_2+\norm{v}_{Y_\eps}+\eps\norm{\nabla\pi}_2
\le C\eps^{-2}\norm{g}_2 .
\end{equation}
\end{lemma}

\begin{proof}
Let $(v,\pi)$ solve \eqref{eq:linear-vel}. By
Proposition~\ref{prop:linear-stability},
\begin{equation}
\label{eq:ND-bound}
\norm{v}_2+\eps\norm{\nabla v}_2=N+\mathcal D\le C\eps^{-2}\norm{g}_2 .
\end{equation}
By \eqref{eq:Psi-a-Psi} and \eqref{eq:deriv-est},
$\norm{U^a}_\infty+\eps\norm{\nabla U^a}_\infty\le C$. Multiplying the
Dirichlet estimate for the Stokes system \cite[Chapter IV]{Galdi} by $\eps$,
we obtain
\[
\eps^3\norm{D^2v}_2+\eps\norm{\nabla\pi}_2
\le C\bigl(\eps\norm{g}_2+\eps\norm{\nabla v}_2+\norm{v}_2\bigr).
\]
This and \eqref{eq:ND-bound} imply \eqref{eq:solvability-est}.

For fixed $\eps>0$, let $S^\eps:L^2\to V$ map $g$ to the velocity in the
Stokes system $-\eps^2\Delta v+\nabla\pi=g$ with homogeneous Dirichlet data.
The linearized problem is equivalent to
\[
v+S^\eps\bigl((U^a\cdot\nabla)v+(v\cdot\nabla)U^a\bigr)=S^\eps g .
\]
The second term on the left defines a compact operator on $V$ by the compact
embedding $V\hookrightarrow H^1$. Estimate \eqref{eq:ND-bound} and the
Fredholm alternative yield existence and uniqueness of the velocity. The
Stokes equations then determine the pressure.
\end{proof}

\subsection{The nonlinear iteration}

\begin{proposition}
\label{prop:nonlinear}
For $0\le\eta\le\eta_*$ and $\eps>0$ sufficiently small, \eqref{eq:nonlinear}
has a solution $(v,\pi)$ satisfying
\begin{equation}
\label{eq:nonlinear-est}
\norm{v}_{Y_\eps}\le C_K\eta\eps^{K-3/2},\qquad
\norm{v}_{H^2}\le C_K\eta\eps^{K-9/2}.
\end{equation}
\end{proposition}

\begin{proof}
Given $u\in V$, take $g=R_U-(u\cdot\nabla)u$ in Lemma~\ref{lem:solvability}
and denote the resulting velocity by $M(u)$. The embedding
$H^2(\Om)\hookrightarrow L^\infty(\Om)$ and the Poincar\'e inequality give
\[
\norm{(u\cdot\nabla)w}_2\le C\norm{u}_{H^2}\norm{\nabla w}_2
\le C\eps^{-4}\norm{u}_{Y_\eps}\norm{w}_{Y_\eps}.
\]
By \eqref{eq:RU} and \eqref{eq:solvability-est},
\begin{equation}
\label{eq:M-bound}
\norm{M(u)}_{Y_\eps}\le C_0\eta\eps^{K-3/2}+C_1\eps^{-6}\norm{u}_{Y_\eps}^2,
\end{equation}
\begin{equation}
\label{eq:M-lipschitz}
\norm{M(u)-M(w)}_{Y_\eps}\le
C_1\eps^{-6}\bigl(\norm{u}_{Y_\eps}+\norm{w}_{Y_\eps}\bigr)\norm{u-w}_{Y_\eps}.
\end{equation}
On the closed ball of radius $2C_0\eta\eps^{K-3/2}$ centered at zero in $V$,
\eqref{eq:M-lipschitz} bounds the Lipschitz constant of $M$ by
$4C_0C_1\eta\eps^{K-15/2}$. Choose $\eps$ sufficiently small that this bound is
less than $1/2$. By \eqref{eq:M-bound}, $M$ maps the ball into itself. Its
fixed point satisfies \eqref{eq:nonlinear-est}.
\end{proof}

\subsection{The velocity expansion and the interior vorticity}

\begin{proof}[Proof of Theorem~\ref{thm:main}]
The bounds on $\Psi-\bar\Psi$ and $U-E$ follow from
Proposition~\ref{prop:Q}, the equivalence of norms on $\mathcal E$ and the identity
$U-E=Q/(U+E)$. By Proposition~\ref{prop:nonlinear} and Stokes regularity,
$U^\eps=U^a+v$ and $p^\eps=p^a+\pi$ solve \eqref{eq:NS}. For fixed $\eps>0$,
$U^\eps\in H^2$ implies $(U^\eps\cdot\nabla)U^\eps\in H^1$. Iterating the
Stokes regularity estimates with smooth boundary data gives a smooth solution.
In each boundary collar, $(\psi_0^p)_Y=U-E$, and outside the collars,
$U^a=J\nabla\Psi_K^e$. Thus \eqref{eq:approx} and \eqref{eq:Psi-a-Psi} give
\[
\norm{U^a-U^e-\chi_b(\rho)\bigl(U(s,\rho/\eps)-E(s)\bigr)\tau(s)}_{L^\infty(\Om)}
\le C\eta\eps .
\]
Together with \eqref{eq:nonlinear-est}, this proves \eqref{eq:expansion}.

Take $K_0\Subset O\Subset\Om$ and set $w=\omega^\eps-a^\eps$. Using
$\norm{U^\eps}_\infty\le C$, the interior elliptic estimate for
$\eps^2\Delta w=U^\eps\cdot\nabla w$ and the exponential decay of the boundary
layers, we obtain
\[
\norm{w}_{L^\infty(K_0)}\le C_{K_0,O}\eps^{-2}\norm{w}_{H^1(O)}
\le C_{K,K_0,O}\eta\eps^{K-13/2},
\]
where the last inequality follows from $-\Delta\Psi_K^e=a^\eps$ and
\eqref{eq:nonlinear-est}. Finally, the bound $|a^\eps-a_0|\le C_K\eta\eps$ in
\eqref{eq:deriv-est} yields \eqref{eq:vorticity}.
\end{proof}

\section{Proof of the compactness lemma}
\label{sec:compactness}

The energy and positivity estimates in Section~\ref{sec:linear} give
$\mathcal D+Z\le C(N+F)$. It remains to prove $N\le C\eps^{-2}F$. Suppose that
Lemma~\ref{lem:compactness} fails. Then the estimate cannot hold uniformly, no
matter how small the parameter ranges are. Taking $\eta_*=\eps_*=1/j$ and
$C=j$, we find $0\le\eta_j\le1/j$, $0<\eps_j\le1/j$ and a solution of
\eqref{eq:linear-vel} with $\eps_j^2N>jF$. Set $(v_j,\pi_j,g_j)=N^{-1}(v,\pi,g)$
and use the subscript $j$ for the quantities associated with this normalized problem.
By \eqref{eq:DZ}, we obtain
\begin{equation}
\label{eq:seq}
\eta_j\to0,\qquad \eps_j\to0,\qquad N_j=1,\qquad
F_j/\eps_j^2\to0,\qquad \mathcal D_j+Z_j\le C .
\end{equation}
Since $\Phi_j|_{\Gamma_0}=0$, the Poincar\'e inequality gives
$\norm{\Phi_j}_{H^1}\le C$. By compactness of the embedding and weak
continuity of the trace, we may pass to a subsequence such that
\begin{equation}
\label{eq:conv}
\Phi_j\rightharpoonup\Phi_0\ \ \text{in }H^1(\Om),\qquad
\Phi_j\to\Phi_0\ \ \text{in }L^2(\Om),
\qquad
c_{i,j}:=\Phi_j|_{\Gamma_i}\to c_{i,0}=\Phi_0|_{\Gamma_i},\qquad
c_{0,j}=c_{0,0}=0 .
\end{equation}
Indeed, each boundary constant equals the average of the corresponding trace.

Let $\Psi_j$ and $\Psi_j^a$ denote the leading-order Euler stream function and
the approximate stream function, respectively. By Proposition~\ref{prop:Q},
$\Psi_j\to\bar\Psi$ in $C^k(\bar\Om)$ for every fixed nonnegative integer $k$.
We often suppress $j$ on the normalized solution, the data and the background flow.
All coefficients are then evaluated at $(\eta_j,\eps_j)$. In particular, $a_0=a_0(\eta_j)$. Near each
$\Gamma_i$, set
\begin{equation}
\label{eq:t}
t=\sigma(\Psi-\Psi|_{\Gamma_i}),\qquad
t^a=\sigma(\Psi^a-\Psi^a|_{\Gamma_i}).
\end{equation}
By \eqref{eq:sigma} and \eqref{eq:Psi-a-Psi}, in a fixed narrow boundary
collar we have $c\le\partial_{\rho}t\le C$ and $c\le\partial_{\rho}t^a\le C$. Since
both functions vanish at the wall, integration in the normal direction gives
$c\rho\le t\le C\rho$ and $c\rho\le t^a\le C\rho$, uniformly in $i,j$.

\subsection{The interior limit and vorticity flux across closed streamlines}\label{sec:interior}

In the interior we use cutoffs that are constant along the streamlines of the
approximate solution. This eliminates the transport term even near stagnation
points.

\begin{lemma}
\label{lem:interior}
For every open set $O\Subset\Om$, we have
$\norm{q_j}_{H^1(O)}+\norm{\Phi_j}_{H^3(O)}\le C_O$. Along a common
subsequence, $q_j\to q_0=\Delta\Phi_0$ in $L^2_{\mathrm{loc}}$,
$q_j\rightharpoonup q_0$ in $H^1_{\mathrm{loc}}$ and
$\Phi_j\to\Phi_0$ in $H^2_{\mathrm{loc}}$.
\end{lemma}

\begin{proof}
On any $K\Subset\Om$, the Euler vorticity is constant and the Prandtl layers
and all their derivatives needed below are exponentially small. By
\eqref{eq:Psi-a-Psi} and \eqref{eq:deriv-est},
\[
\Psi_j^a\to\bar\Psi\ \ \text{in }C^4(K),\qquad
\norm{\omega_j^a-a^{\eps_j}}_{C^1(K)}=o(\eps_j^2).
\]
Let $0\le\vartheta\le1$ be smooth, equal to zero near the origin and to one
on $[\delta,\infty)$. Set $\chi_j=\vartheta(t^a)$ in each boundary collar and
$\chi_j=1$ elsewhere. Choose $\delta>0$ so small that $\chi_j=1$ near the
inner edge of every collar and in a fixed neighborhood of $O$. Then all
$\chi_j$ vanish in a common neighborhood of the boundary. Moreover,
$T_j^a\chi_j=0$ and $\norm{\chi_j}_{W^{1,\infty}}\le C$. The argument allows
$\bar\Psi$ to change sign in the interior and to take the same value on
different boundary components.

Test \eqref{eq:linear-curl} with $\chi_j^4q_j/\eps_j^2$. The entire transport
term vanishes since
$\int\chi_j^4T_j^a(q_j^2)=-\int q_j^2T_j^a(\chi_j^4)=0$. Expanding the square
and integrating by parts using $q_j=\Delta\Phi_j$, we obtain
\[
\int\nabla q_j\cdot\nabla(\chi_j^4q_j)
=\norm{\nabla(\chi_j^2q_j)}_2^2-4\int\chi_j^2|\nabla\chi_j|^2q_j^2,
\]
\[
\int\chi_j^2q_j^2=-\int\nabla(\chi_j^2q_j)\cdot\nabla\Phi_j
\le\norm{\nabla(\chi_j^2q_j)}_2N_j .
\]
Estimating the right-hand side by means of
$\norm{\chi_j^4q_j}_{H_0^1}\le C\norm{\nabla(\chi_j^2q_j)}_2$ and canceling
the common factor, we find
\[
\norm{\nabla(\chi_j^2q_j)}_2\le CN_j
+C\eps_j^{-2}\norm{\nabla\omega_j^a}_{L^\infty(\mathrm{supp}\,\chi_j)}N_j
+CF_j/\eps_j^2 .
\]
This gives the interior $H^1$ bound for $q_j$. For $O\Subset O_1\Subset\Om$,
the interior elliptic estimate for $\Delta\Phi_j=q_j$ gives
\[
\norm{\Phi_j}_{H^3(O)}\le
C_{O,O_1}\bigl(\norm{q_j}_{H^1(O_1)}+\norm{\Phi_j}_{L^2(O_1)}\bigr).
\]
The conclusion follows by compactness and a diagonal argument.
\end{proof}

\begin{lemma}
\label{lem:Phi0}
There exists a constant $c\in\R$ such that $q_0=-c$ and
\begin{equation}
\label{eq:Phi0}
\Phi_0=c\Psi_*+\sum_{i=1}^{m}c_{i,0}H_i\in\mathcal E,\qquad
\Phi_j\to\Phi_0\ \ \text{in }L^2(\Om)\ \ \text{and }H^2_{\mathrm{loc}}(\Om).
\end{equation}
\end{lemma}

\begin{proof}
\textit{Along a streamline.} For fixed $\varphi\in C_c^\infty(\Om)$,
\eqref{eq:linear-curl} gives
\[
\eps_j^2\int\nabla q_j\cdot\nabla\varphi-\int q_jT_j^a\varphi
-\int\varphi\,v_j\cdot\nabla\omega_j^a=\ip{R_j,\varphi}.
\]
Passing to the limit by Lemma~\ref{lem:interior}, we obtain
$J\nabla\bar\Psi\cdot\nabla q_0=0$. Fix a regular value $t_0$ of $\bar\Psi$
such that $t_0\ne\bar\Psi|_{\Gamma_i}$ for $0\le i\le m$. The level set
$\{\bar\Psi=t_0\}$ lies a positive distance from the boundary and consists of
smooth simple closed curves. Choose one component $C_{t_0}$ with
parametrization $x_0(s)$ by arclength $s$. Solve
\[
x_t=\frac{\nabla\bar\Psi(x)}{|\nabla\bar\Psi(x)|^2},\qquad x(s,t_0)=x_0(s).
\]
Since $\partial_t[\bar\Psi(x(s,t))]=1$, we have $\bar\Psi(x(s,t))=t$. Choose
a sufficiently small interval $[t_1,t_2]$ about $t_0$. For each
$t\in[t_1,t_2]$, $x(\cdot,t)$ traces a closed streamline $C_t$. These
streamlines form an annulus in $\Om$. Since $x_s\perp x_t$ and the arclength
element on $C_t$ is $d\ell=|x_s|\,ds$, we have
\[
dx=|x_s||x_t|\,ds\,dt=\frac{d\ell\,dt}{|\nabla\bar\Psi|}.
\]
In this annulus, $J\nabla\bar\Psi$ is tangent to $C_t$ and never vanishes.
Hence $\partial_s[q_0(x(s,t))]=0$, so that $q_0=g(t)$ for some
$g\in H^1(t_1,t_2)$. At this stage $g$ may depend on the annulus. For example, the two eddies in
Figure~\ref{fig:geometry}(b) may give different functions $g$ on the same
interval of regular values.

\smallskip
\noindent\textit{Flux across streamlines.} For arbitrary
$k\in C_c^\infty(t_1,t_2)$, set $h(t)=\int_{t_1}^{t}k(s)\,ds$ and extend $h$
by constants at both ends. Take $K_j=h(\Psi_j^a)$ in the annulus and extend it
by the constants $h(t_1)$ and $h(t_2)$ across $C_{t_1}$ and $C_{t_2}$,
respectively. Since $h$ is constant near the endpoints and $\Psi_j^a$
converges uniformly to $\bar\Psi$ on the annulus, the extension belongs to
$H^2(\Om)$ for all sufficiently large $j$, with
\[
\nabla K_j=k(\Psi_j^a)\nabla\Psi_j^a\ \ \text{in the annulus},\qquad
\nabla K_j=0\ \ \text{outside it},\qquad T_j^aK_j=0 .
\]
Test the velocity equation with $J\nabla K_j$. By \eqref{eq:weak} and
$\int_\Om v_j\cdot\nabla K_j=0$, we obtain
\begin{equation}
\label{eq:flux}
\int_\Om\nabla q_j\cdot\nabla K_j
=-\frac{1}{\eps_j^2}\Bigl(\int_\Om g_j\cdot J\nabla K_j
+\int_\Om(\omega_j^a-a^{\eps_j})v_j\cdot\nabla K_j\Bigr)=o(1).
\end{equation}
Here we used \eqref{eq:seq}, the estimate
$\norm{\omega_j^a-a^{\eps_j}}_\infty=o(\eps_j^2)$ on the annulus, and the fact
that $\nabla K_j$ vanishes outside it. Even when $C_t$ encloses a hole,
$J\nabla K_j$ is a divergence-free test field compactly supported in $\Om$.
Since $K_j$ may take different constant values on different boundary
components, there is no need to impose
$\int_{t_1}^{t_2}k(t)\,dt=0$.

Since $\nabla K_j\to k(\bar\Psi)\nabla\bar\Psi$ uniformly on the annulus, we
may let $j\to\infty$. Using the weak convergence of $\nabla q_j$ there and
$\nabla q_0=g'(\bar\Psi)\nabla\bar\Psi$, we obtain by a change of variables
\[
0=\int_{\mathrm{annulus}}k(\bar\Psi)g'(\bar\Psi)|\nabla\bar\Psi|^2\,dx
=\int_{t_1}^{t_2}k(t)g'(t)\Bigl(\int_{C_t}|\nabla\bar\Psi|\,d\ell\Bigr)dt.
\]
The inner integral is strictly positive. Since $k$ is arbitrary, $g'=0$.

\smallskip
\noindent\textit{From the annuli to the whole domain.} Since
$-\Delta\bar\Psi$ is constant, $\bar\Psi$ is real analytic in $\Om$. As
$\bar\Psi$ is nonconstant, at least one of its partial derivatives is not
identically zero. Thus its critical set has measure zero. Let $\Sigma$ consist
of the critical values of $\bar\Psi$ and its constant values on the boundary
components. By Sard's theorem, $|\Sigma|=0$. Near each point where
$\nabla\bar\Psi\ne0$, we may use $\bar\Psi$ and one of $x_1,x_2$ as local
coordinates. A change of variables shows that the set of points in this
neighborhood with $\bar\Psi(x)\in\Sigma$ has measure zero. Covering the
regular points by countably many such neighborhoods gives
$|\bar\Psi^{-1}(\Sigma)|=0$.

The remaining points can be covered by countably many annuli of the above
form. Hence $\nabla q_0=0$ almost everywhere. Since $q_0\in H^1_{\mathrm{loc}}
(\Om)$ and $\Om$ is connected, $q_0$ is a single constant, say $-c$,
throughout $\Om$. Solving the Dirichlet problem $\Delta\Phi_0=-c$ with the
boundary values in \eqref{eq:conv} gives \eqref{eq:Phi0}.
\end{proof}

\subsection{Determining the limiting stream function by quadratic test
functions}

By \eqref{eq:Phi0}, $\Phi_0\in\mathcal E$. Weak $H^1$ convergence preserves the
constancy of the trace on each boundary component, but it does not allow us to
deduce $\partial_n\Phi_0=0$ from $\partial_n\Phi_j=0$. By
\eqref{eq:integral-cond}, all $m+1$ coefficients of $\Phi_0$ vanish once we
show that
\[
\int_{\Gamma_i}e_i^2\,\partial_n\Phi_0\,ds=0
\]
for each boundary component.

Fix $\Gamma_i$. In its collar $C_i$ we use \eqref{eq:t} and write
$\phi=\Phi-\Phi|_{\Gamma_i}$ and $\phi_j=\Phi_j-c_{i,j}$. Choose a smooth
cutoff $\beta$ equal to one near zero with support so small that $\beta(t)$
vanishes near the inner edge of the collar. Define the test function, extended
by zero outside the collar, by
\[
h_0(t)=\tfrac12t^2\beta(t),\qquad \Theta_0=h_0(t).
\]
Let $\bar\Theta_0$ be obtained by replacing $\Psi$ with $\bar\Psi$. Then
$\Theta_0\to\bar\Theta_0$ in $C^4$, and on $\Gamma_i$ we have
$\bar\Theta_0=\partial_n\bar\Theta_0=0$ and $\Delta\bar\Theta_0=e_i^2$. Since
$\Delta\Phi_0$ is constant and $\int_{C_i}\Delta\bar\Theta_0\,dx=0$, Green's
formula gives
\begin{equation}
\label{eq:quadratic}
\lim_{j\to\infty}\int_{C_i}\phi_j\Delta^2\Theta_0\,dx
=\int_{C_i}(\Phi_0-c_{i,0})\Delta^2\bar\Theta_0\,dx
=-\int_{\Gamma_i}e_i^2\,\partial_n\Phi_0\,ds .
\end{equation}
The test function $h_0(t^a)$ is constant along the streamlines of the
approximate solution, so $T^ah_0(t^a)=0$. Integrating the vorticity coupling
term by parts, we obtain
\[
-\int_{C_i}h_0(t^a)\,v\cdot\nabla\omega^a
=\sigma\int_{C_i}\phi\,h_0'(t^a)\,T^a\omega^a .
\]
The outer vorticity is constant. By \eqref{eq:deriv-est},
$|\partial_s\omega^a|+\eps|\partial_{\rho}\omega^a|\le
C\eta\eps^{-1}e^{-\gamma \rho/\eps}$. Since $t^a$ vanishes at the wall and
$\partial_{s\rho}t^a$ is uniformly bounded, $|t^a|+|\partial_st^a|\le C\rho$. By
\eqref{eq:coords}, decreasing $\gamma$ slightly gives
\[
|T^a\omega^a|\le C\bigl(|\partial_s\omega^a|+\rho|\partial_{\rho}\omega^a|\bigr)
\le C\eta\eps^{-1}e^{-\gamma \rho/\eps}.
\]
Thus Hardy's inequality yields
\[
\Bigl|\int_{C_i}\phi\,h_0'(t^a)T^a\omega^a\Bigr|
\le\frac{C\eta}{\eps}\norm{\frac{\phi}{\rho}}_{L^2(C_i)}
\norm{\rho^2e^{-\gamma \rho/\eps}}_{L^2(C_i)}
\le C\eta\eps^{3/2}N .
\]
This bound is insufficient after division by $\eps^2$. We use asymptotic
matching to cancel the leading boundary layer contributions from viscosity and
vorticity coupling.

\begin{lemma}
\label{lem:corrector}
Let $L_\eps^*$ be the formal adjoint of the operator in
\eqref{eq:linear-curl}. There exists a test function $\Theta_\eps$ supported
in $C_i$ and vanishing near the inner edge of the collar such that
$\Theta_\eps=\partial_n\Theta_\eps=0$ on $\Gamma_i$,
$\norm{\Theta_\eps}_{H^1}\le C$ and
\begin{equation}
\label{eq:corrector}
L_\eps^*[\Theta_\eps]=-\eps^2\Delta^2\Theta_0+R_\Theta,\qquad
\norm{\rho R_\Theta}_{L^2(C_i)}\le C\eps^2(\sqrt{\eps}+\eta).
\end{equation}
\end{lemma}

Test \eqref{eq:linear-curl} with $\Theta_{\eps_j}$. Since $\phi_j$ and its
normal derivative vanish on $\Gamma_i$, integration by parts gives
\[
\int_{C_i}\phi_jL_{\eps_j}^*[\Theta_{\eps_j}]=\ip{R_j,\Theta_{\eps_j}}.
\]
By \eqref{eq:corrector} and Hardy's inequality,
\[
\Bigl|\int_{C_i}\phi_j\Delta^2\Theta_0\Bigr|
\le C\Bigl(\frac{F_j}{\eps_j^2}+(\sqrt{\eps_j}+\eta_j)N_j\Bigr)\to0 .
\]
Combining this with \eqref{eq:quadratic}, we find for each $i=0,\dots,m$ that
\[
\int_{\Gamma_i}e_i^2\,\partial_n\Phi_0\,ds=0 .
\]
Since $\Phi_0\in\mathcal E$, these are precisely the conditions in
\eqref{eq:integral-cond} with $G=\Phi_0$. It follows from
Section~\ref{sec:construction} that $\Phi_0=0$.

\begin{proof}[Proof of Lemma~\ref{lem:corrector}]
\textit{Boundary layer error of the quadratic test function.} Integration by
parts in \eqref{eq:linear-curl} gives
\[
L_\eps^*[\Theta]=-\eps^2\Delta^2\Theta-\Delta(T^a\Theta)-J\nabla\omega^a
\cdot\nabla\Theta .
\]
For $\Theta=h(t^a)$, we have $T^a\Theta=0$. Hence \eqref{eq:omega-a} yields
\begin{equation}
\label{eq:adjoint-h}
L_\eps^*[h(t^a)]=-\eps^2\{\Delta^2h(t^a)-\sigma h'(t^a)\Delta\omega^a\}
-\sigma h'(t^a)R_\Psi .
\end{equation}
Take $h=h_0$. Near the wall, where $\beta(t^a)=1$, the quantity in braces is
\[
(\omega^a)^2+2|D^2\Psi^a|^2-4\nabla\Psi^a\cdot\nabla\omega^a
-2\sigma t^a\Delta\omega^a .
\]
We evaluate the Euler and Prandtl contributions separately using
\eqref{eq:approx}. With $Y=\rho/\eps$, \eqref{eq:Deps} gives
\[
t^a(s,\eps Y)=\eps\psi+O(\eps^2\langle Y\rangle^2),\qquad
\partial_{\rho}t^a=U+O(\eps\langle Y\rangle),
\]
\[
\partial_{\rho\rho}t^a=\eps^{-1}U_Y+O(1),\qquad
-\sigma\omega^a=\eps^{-1}U_Y+O(1),
\]
\[
-\sigma\partial_{\rho}\omega^a=\eps^{-2}U_{YY}+O(\eps^{-1}e^{-\gamma Y}),\qquad
-\sigma\Delta\omega^a=\eps^{-3}U_{YYY}+O(\eps^{-2}e^{-\gamma Y}).
\]
For the Euler terms, $\Delta\Psi_K^e$ is spatially constant and
\eqref{eq:Psi-a-Psi} gives
$\norm{\sigma(\Psi_K^e-\Psi^a|_{\Gamma_i})-t}_{C^4(C_i)}\le C\eps$. In the
transition region of $\beta$, the boundary layer terms are smaller than any
power of $\eps$. Consequently,
\begin{equation}
\label{eq:f0}
L_\eps^*[h_0(t^a)]=-\eps^2\Delta^2\Theta_0+f_0+O(\eps e^{-\gamma Y}+\eps^3),
\qquad
f_0=-3U_Y^2-4UU_{YY}-2\psi U_{YYY}.
\end{equation}
Here we have decreased $\gamma$ slightly to absorb polynomial factors in $Y$.

\smallskip
\noindent\textit{The corrector equation and far-field matching.} In the
collar set $\tilde g(s,Y)=t^a(s,\eps Y)/\eps$. For any smooth profile
$B(s,Y)$, \eqref{eq:coords} and \eqref{eq:Deps} give
\[
L_\eps^*[\eps^2B]=-D_\eps^2B-D_\eps\bigl[H^{-1}(\tilde g_YB_s-\tilde g_sB_Y)
\bigr]+H^{-1}\bigl[(D_\eps\tilde g)_YB_s-(D_\eps\tilde g)_sB_Y\bigr].
\]
Setting $H=1$, $D_\eps=\partial_{YY}$ and $\tilde g=\psi$ gives the leading
boundary layer operator
\[
K_{\mathrm{in}}B=-B_{YYYY}-\partial_{YY}(UB_s+VB_Y)+U_{YY}B_s-U_{sY}B_Y .
\]
Using $U\psi_s+V\psi_Y=0$ and $UU_{sY}+VU_{YY}=U_{YYY}$, we obtain
$K_{\mathrm{in}}[\psi^2/2]=f_0$. To cancel $f_0$, we replace the quadratic
profile $\psi^2/2$ by a profile $\zeta$ satisfying
\[
K_{\mathrm{in}}\zeta=0,\qquad \zeta|_{Y=0}=\zeta_Y|_{Y=0}=0,\qquad
\zeta-\psi^2/2=O(1+Y).
\]
With respect to $ds\,dY$, $K_{\mathrm{in}}$ is the formal adjoint of
$\partial_YL^p$. In the coordinates $(l,\xi)=(s,\psi(s,Y))$, write
$w^*=\partial_\xi\zeta$. For any periodic test function $\varphi$ compactly
supported in $0<Y<\infty$, set $w=U\varphi_Y-U_Y\varphi$. By \eqref{eq:LpP}
and $d\xi=U\,dY$,
\[
\iint(\partial_YL^p\varphi)\,\zeta\,ds\,dY=-\iint(Pw)\,w^*\,dl\,d\xi,\qquad
P=\partial_l-U\partial_{\xi\xi}-\frac{U_{YY}}{U^2}.
\]
It therefore suffices to solve
$P^*w^*=-w_l^*-(Uw^*)_{\xi\xi}-(U_{YY}/U^2)w^*=0$. Imposing
$w^*(l,0)=0$ and writing $w^*=\xi+z$, we obtain
\[
(-\partial_l-E\partial_{\xi\xi})z
=\partial_{\xi\xi}\bigl[(U-E)(\xi+z)\bigr]+\frac{U_{YY}}{U^2}(\xi+z),\qquad
z(l,0)=0 .
\]
Write $z=c_\infty+\tilde z$ and fix a sufficiently large $d$. Choose the
regularity index in Proposition~\ref{prop:Q} sufficiently large and decrease
$\gamma$ slightly to absorb the factor $\xi$. The part of the right-hand side
independent of $z$ is then $O(\eta)$ in $\norm{\cdot}_{d,\gamma}$, and
\[
\norm{\partial_{\xi\xi}[(U-E)z]+\frac{U_{YY}}{U^2}z}_{d,\gamma}
\le C_d\eta\bigl(|c_\infty|+\norm{\tilde z}_{d+1,\gamma}\bigr).
\]
Since $E$ is uniformly bounded away from zero and its derivatives of the
required orders are uniformly bounded, the constant in
Lemma~\ref{lem:half-line} with $\delta=-1$ is independent of $\eta$. The
contraction mapping theorem yields a solution with
$|c_\infty|+\norm{\tilde z}_{d+1,\gamma}\le C_d\eta$. Integrating $w^*$ from
the wall gives
\begin{equation}
\label{eq:zeta}
\zeta(l,\xi)=\tfrac12\xi^2+c_\infty\xi+Q^*(l,\xi)-Q^*(l,0),\qquad
Q^*(l,\xi)=-\int_\xi^\infty\tilde z(l,y)\,dy .
\end{equation}
Thus $Q^*$ and its derivatives of the required orders are $O(\eta e^{-\gamma
\xi})$, and $(Q^*)_\xi(l,0)=-c_\infty$. Since
$K_{\mathrm{in}}[Q^*(s,0)]=0$ and $K_{\mathrm{in}}\psi=-2U_{YYY}$, we obtain
\begin{equation}
\label{eq:zeta-cancel}
f_0-2c_\infty U_{YYY}+K_{\mathrm{in}}[Q^*(s,\psi)]=0 .
\end{equation}

\smallskip
\noindent\textit{The composite test function and its remainder.} Choose a
fixed cutoff $\chi(\rho)$ equal to one near the wall and zero near the inner edge
of the collar. Set
\begin{equation}
\label{eq:composite}
\Theta_\eps=\beta(t^a)\bigl[\tfrac12(t^a)^2+\eps c_\infty t^a\bigr]
+\eps^2\chi(\rho)\bigl[Q^*(s,\psi(s,\rho/\eps))-Q^*(s,0)\bigr].
\end{equation}
By \eqref{eq:lead} and \eqref{eq:approx}, $\partial_{\rho}t^a=U(s,0)$ at the wall.
Thus $\Theta_\eps(s,0)=0$ and
$\partial_{\rho}\Theta_\eps(s,0)=\eps U(s,0)[c_\infty+(Q^*)_\xi(s,0)]=0$.
Moreover, \eqref{eq:composite} gives $\norm{\Theta_\eps}_{H^1}\le C$.

The cutoff in the linear matching term is also constant along the streamlines
of the approximate solution. Hence \eqref{eq:adjoint-h} gives
\[
L_\eps^*[\eps c_\infty t^a\beta(t^a)]
=2\sigma\eps^3c_\infty\Delta\omega^a-\sigma\eps c_\infty R_\Psi
+O(\eps^3)
=-2c_\infty U_{YYY}+O(\eps e^{-\gamma Y}+\eps^3).
\]
In the first equality, we used \eqref{eq:residual-est} and \eqref{eq:deriv-est} to
estimate the boundary layer terms in the transition region of the cutoff. Next
take $B=Q^*(s,\psi)$. By \eqref{eq:approx}, for $p+q\le4$,
\[
|\partial_s^p\partial_Y^q(\tilde g-\psi)|+|\partial_s^p\partial_Y^q(H-1)|
\le C\eps\langle Y\rangle^M .
\]
This follows by Taylor expansion of the smooth outer solution at $\rho=0$ and
exponential decay of the higher-order boundary layers. Substituting this bound
into the formula for $L_\eps^*[\eps^2B]$ and using the exponential decay of
$B$ and its derivatives, we obtain
\[
L_\eps^*[\eps^2\chi B]=K_{\mathrm{in}}B+O(\eps e^{-\gamma Y}).
\]
The error in the transition region of $\chi$ is smaller than any power of
$\eps$.

Finally, for any smooth function $B$, the identity
$\Delta U^a=-J\nabla\omega^a$ gives
\[
L_\eps^*B=-\eps^2\Delta^2B-U^a\cdot\nabla\Delta B
-2\sum_{k=1}^{2}(\partial_kU^a)\cdot\nabla\partial_kB .
\]
For $B=\chi(\rho)Q^*(s,0)$, we have $\norm{B}_{C^4}\le C\eta$. By
\eqref{eq:deriv-est}, $|U^a|+|\nabla U^a|\le C(1+\eps^{-1}e^{-\gamma Y})$. It
follows that
\[
|L_\eps^*[\eps^2\chi(\rho)Q^*(s,0)]|\le C\eta(\eps^2+\eps e^{-\gamma Y}).
\]
Combining the estimates for these three terms with \eqref{eq:f0} and
\eqref{eq:zeta-cancel}, we find
\[
|R_\Theta|\le C\bigl(\eps e^{-\gamma \rho/\eps}+\eps^3+\eta\eps^2\bigr).
\]
Since $\norm{\rho\eps e^{-\gamma \rho/\eps}}_{L^2(C_i)}\le C\eps^{5/2}$, this proves
\eqref{eq:corrector}.
\end{proof}

\subsection{A positivity estimate for the nonzero modes near the boundary}\label{sec:nonzero}

Since $\Phi_0=0$, \eqref{eq:Phi0} gives $\Phi_j\to0$ in $L^2(\Om)$ and in
$H^2_{\mathrm{loc}}(\Om)$. By \eqref{eq:seq} and the skew-symmetry of $T$,
\begin{equation}
\label{eq:TPhi}
\norm{T\Phi_j}_2^2=-\int_\Om\Phi_j\,T(T\Phi_j)
\le\norm{U^e}_\infty\norm{\Phi_j}_2Z_j\to0 .
\end{equation}
Since $E\ge c>0$ on every boundary component, $|U^e|$ is bounded away from
zero in a fixed boundary collar. Thus the derivative $T\Phi_j/|U^e|$ along the
streamlines tends to zero in $L^2$ in this collar. It remains to estimate the
derivative across the streamlines.

\subsubsection{Streamline coordinates near the boundary}

Fix $\Gamma_i$ and write $\phi_j=\Phi_j-c_{i,j}$ in the collar $C_i$. Then
$\phi_j=\partial_n\phi_j=0$ on $\Gamma_i$, $\nabla\phi_j=\nabla\Phi_j$, and
$\phi_j\to0$ in $L^2(C_i)$ since $c_{i,j}\to0$. Choose $t_*>0$ sufficiently
small that $\partial_{\rho}t\ge c>0$ for $0\le t\le4t_*$. The streamline
coordinates below depend on $j$. Solving $t=t(s,\rho)$ for $\rho=\rho(t,s)$, we
parametrize each streamline by
\[
X(t,s)=\gamma(s)+\rho(t,s)\nnin(s),\qquad 0\le s\le L .
\]
Differentiation with respect to $s$ at fixed $t$ gives
\[
\rho_s=-\frac{t_s}{t_{\rho}},\qquad
X_s=H\tau-\frac{t_s}{t_{\rho}}\nnin,\qquad
U^e=t_{\rho}\tau-H^{-1}t_s\nnin=\frac{t_{\rho}}{H}X_s .
\]
Here the coefficients on the right are evaluated at $(s,\rho(t,s))$, and
$t_s,t_{\rho}$ denote partial derivatives in the original coordinates. Let
$x(\lambda)$ be a particle trajectory, so that $\dot x=U^e(x)$ with $\lambda$
denoting time. Since $x(\lambda)=X(t,s(\lambda))$, we have
$ds/d\lambda=t_{\rho}/H$. We normalize the travel time around each streamline to
$2\pi$ by setting
\[
\alpha(t)=2\pi\Bigl(\int_0^L\frac{H}{t_{\rho}}(a,\rho(t,a))\,da\Bigr)^{-1},\qquad
\theta(t,s)=\alpha(t)\int_0^s\frac{H}{t_{\rho}}(a,\rho(t,a))\,da .
\]
Along this trajectory, $\dot t=0$ and $\dot\theta=\alpha(t)$. Hence for any
smooth function $g$,
\[
(Tg)(x(\lambda))=U^e(x(\lambda))\cdot\nabla g(x(\lambda))
=\frac{d}{d\lambda}g(x(\lambda))=\alpha(t)\,\partial_\theta g .
\]
Together with $\rho_t=1/t_{\rho}$ and $\theta_s=\alpha H/t_{\rho}$, this gives
\begin{equation}
\label{eq:streamline}
T=\alpha(t)\partial_\theta,\qquad
dx=H\,d\rho\,ds=\frac{H}{t_{\rho}}\,dt\,ds=\frac{1}{\alpha(t)}\,dt\,d\theta .
\end{equation}
On $0\le t\le4t_*$ we have $0<c\le\alpha(t)\le C$. The derivative $\alpha'$
and the first derivatives of the coordinate map and its inverse are bounded
uniformly in $j$. Let $\mathcal C=\{x\in C_i:0<t(x)<t_*\}$. Since
$d\lambda=d\ell/|\nabla\Psi|=d\theta/\alpha(t)$, the time average along a
streamline and the deviation from this average in $\mathcal C$ are
\[
\bar g(t)=\frac{1}{2\pi}\int_0^{2\pi}g(t,\theta)\,d\theta,\qquad
g^\perp(t,\theta)=g(t,\theta)-\bar g(t).
\]
Both $g^\perp$ and $\partial_tg^\perp$ have zero angular mean, and
$\partial_\theta g^\perp=Tg/\alpha$. Applying the Poincar\'e inequality on
each streamline and integrating in $t$, we obtain
\begin{equation}
\label{eq:Poincare}
\norm{g^\perp}_{H^1(\mathcal C)}
\le C\bigl(\norm{Tg/\alpha}_{L^2(\mathcal C)}+\norm{\partial_t(Tg/\alpha)}_{L^2(\mathcal C)}
\bigr)
\le C\norm{Tg}_{H^1(\mathcal C)}.
\end{equation}

\subsubsection{Choice of the weight and the positivity estimate}\label{sec:weight}

Taking $g=\phi_j$ in \eqref{eq:Poincare} gives only a uniform bound. With the
multiplier $T\phi$, the commutator contributes $CNZ$ in the transport estimate
and $C\mathcal D^2$ in the viscous estimate. In the collar set $A=|\nabla\Psi|^2$,
$\tau_\parallel=U^e/\sqrt{A}$ and $n_\perp=\nabla\Psi/\sqrt{A}$. By
Section~\ref{sec:linear}, $\Delta(T\phi)-Tq=2S:D^2\phi$. The identity
$D^2\phi\,U^e=\nabla(T\phi)-(DU^e)^T\nabla\phi$ controls every second
derivative with at least one tangential differentiation. For the pure normal
second derivative, the available bound is $\norm{D^2\Phi}_2=\mathcal D/\eps$.

To cancel this derivative, consider the multiplier $T\phi+\beta\phi$. The
coefficient of the pure normal second derivative in
$\Delta(T\phi+\beta\phi)-Tq$ is $2n_\perp^TSn_\perp+\beta$. Since
$\operatorname{tr}S=0$ and $A=|U^e|^2$, we take
\[
\beta=-2n_\perp^TSn_\perp=2\tau_\parallel^TS\tau_\parallel
=\frac{T|U^e|^2}{|U^e|^2}=T\log A .
\]
Thus $T\phi+\beta\phi=A^{-1}T(A\phi)$.

\begin{lemma}
\label{lem:nonzero}
For the sequence in \eqref{eq:seq},
\begin{equation}
\label{eq:nonzero-est}
\norm{T(A\phi_j)}_{H^1(\mathcal C)}\to0 .
\end{equation}
\end{lemma}

\begin{proof}
We suppress the subscript $j$. Choose a smooth cutoff $\chi=\chi(t)$ equal to
one on $\mathcal C$ and supported in $\{t<2t_*\}$. Set
$W=A^{-1}T(A\phi)=T\phi+(T\log A)\phi$ and take all norms of $W$ over
$\{0<t<2t_*\}$. By \eqref{eq:TPhi} and the convergence $\phi\to0$ in $L^2$,
we have $\norm{W}_2=o(1)$. Since $\phi|_{\Gamma_i}=0$ and $T\phi=T\Phi$, we
also have $\norm{W}_{H^1}\le C(N+Z)$. With this choice of $W$,
\begin{equation}
\label{eq:DW}
\Delta W-Tq=[2S+(T\log A)I]:D^2\phi
+2\nabla(T\log A)\cdot\nabla\phi+\Delta(T\log A)\phi .
\end{equation}
The coefficient of the pure normal second derivative on the right vanishes.
Every remaining second-order term contains a derivative along a streamline.
Using $D^2\phi\,U^e=\nabla(T\phi)-(DU^e)^T\nabla\phi$, we obtain
$\norm{\Delta W-Tq}_{L^2(0<t<2t_*)}\le C(N+Z)$.

Test \eqref{eq:linear-curl} with $\chi^2W$, extended by zero outside the
collar, and write $T^aq=Tq+(T^a-T)q$. On the wall, $\nabla(A\phi)=0$.
Differentiating this identity along the wall gives $D^2(A\phi)U^e=0$, so
$W=\partial_nW=0$ there. By \eqref{eq:DW} and integration by parts,
\[
\int(Tq)\chi^2W=-\int\chi^2|\nabla W|^2+O\bigl(\norm{W}_2(N+Z)\bigr).
\]
For the viscous term, we also have
$\norm{\Delta(\chi^2W)-\chi^2Tq}_2\le C(N+Z)$. Therefore
\[
-\eps^2\int q\,\Delta(\chi^2W)
=-\frac{\eps^2}{2}\int\chi^2T(q^2)+O\bigl(\eps \mathcal D(N+Z)\bigr).
\]
The integral on the right vanishes since $T\chi=0$ and $U^e$ is
divergence-free and tangent to the wall. Also,
$\norm{\nabla(\chi^2W)}_2\le C(N+Z)$. Integrating by parts in the transport
correction and the vorticity coupling term as in the estimate of $J_3$, we
obtain from \eqref{eq:J3-est}
\[
\begin{aligned}
&|\ip{R,\chi^2W}|+\bigl|\ip{(T^a-T)q-v\cdot\nabla\omega^a,\chi^2W}\bigr|\\
&\quad \le\bigl(F+C\eta(N+\mathcal D+Z)\bigr)\norm{\nabla(\chi^2W)}_2\\
&\quad \le C\bigl(F+\eta(N+\mathcal D+Z)\bigr)(N+Z).
\end{aligned}
\]
Combining these estimates and using $\mathcal D+Z\le C(N+F)$ from \eqref{eq:DZ}
together with \eqref{eq:seq}, we find
\[
\int\chi^2|\nabla W|^2
\le C\bigl(\norm{W}_2+\eps \mathcal D+F+\eta(N+\mathcal D+Z)\bigr)(N+Z)=o(1).
\]
Since $\chi=1$ on $\mathcal C$, we have $W\to0$ in $H^1(\mathcal C)$. Now
\eqref{eq:nonzero-est} follows from $T(A\phi)=AW$ and the uniform $C^1$ bound
on $A$.
\end{proof}

\subsubsection{Estimate for the nonzero modes}

Let $p_j=\overline{\phi_j}$. By \eqref{eq:Poincare} and \eqref{eq:nonzero-est},
\[
\norm{A\phi_j-\overline{A\phi_j}}_{H^1(\mathcal C)}
\le C\norm{T(A\phi_j)}_{H^1(\mathcal C)}\to0 .
\]
By \eqref{eq:streamline}, $\norm{\bar g}_{H^1(0,t_*)}\le C\norm{g}_{H^1(\mathcal C)}$.
Dividing $A\phi_j-\overline{A\phi_j}$ by $A$ and averaging along the streamline,
we obtain
\[
\norm{p_j-\overline{A\phi_j}\;\overline{A^{-1}}}_{H^1(0,t_*)}\to0 .
\]
Both $A$ and $A^{-1}$ are bounded away from zero and uniformly bounded in
$C^1$. Hence $\overline{A\phi_j}\to0$ in $H^1(0,t_*)$ if and only if $p_j\to0$ in the same space. Substituting back into the estimate for the nonzero modes gives
\[
\norm{\phi_j-\frac{p_j(t)}{A\,\overline{A^{-1}}(t)}}_{H^1(\mathcal C)}\to0 .
\]
Moreover, $\norm{p_j}_{L^2(0,t_*)}\le C\norm{\phi_j}_2\to0$ and
$\norm{p_j'}_{L^2(0,t_*)}\le CN_j$. Thus the terms in which the derivative
falls on the denominator tend to zero in $L^2$, and
\begin{equation}
\label{eq:nonzero-reduce}
\norm{\nabla\Phi_j-\frac{p_j'(t)}{A\,\overline{A^{-1}}(t)}\nabla t}_{L^2(\mathcal C)}
\to0 .
\end{equation}
Since $A=|\nabla t|^2$, it follows from \eqref{eq:streamline} that it
suffices to prove $\norm{p_j'}_{L^2(0,t_*)}\to0$.

\subsection{A viscous estimate for the streamline average}
\label{sec:zeromode}

Following the choice of weights in \cite[Section~6]{GPXZ}, we test with
$h(t^a)$ to estimate $p_j'$. This eliminates the full transport
term. We replace $h(t^a)$ by $h(t)$ only in the viscous term. The key is to
bound both the vorticity coupling term and the error from this replacement by
quantities of order $\eps^2$. After division by $\eps^2$, we can thus estimate
$\norm{p_j'}_2$ directly, without an additional $\eps$ weight on the zero
mode. For functions of one variable, $\norm{\cdot}_2$ denotes the
$L^2(0,t_*)$ norm. We take $h$ to vanish near $t_*$ and extend it by zero for
$t\ge t_*$. We extend both $h(t)$ and $h(t^a)$ by zero outside the collar.
Since $\partial_n\Phi=0$ and $\Delta t=-\sigma a_0$,
\begin{equation}
\label{eq:Dh}
\begin{aligned}
\int_\Om q\,\Delta h(t)&=-\int_\Om\nabla\Phi\cdot\nabla\Delta h(t),\\
\nabla\Delta h(t)&=A\nabla t\,h'''(t)+(\nabla A-\sigma a_0\nabla t)h''(t).
\end{aligned}
\end{equation}
By \eqref{eq:nonzero-reduce}, the leading terms in this scalar product give
\[
 \frac{p_j'(t)\nabla t}{A\,\overline{A^{-1}}(t)}
 \cdot A\nabla t\,h'''(t)
 =\frac{A}{\overline{A^{-1}}(t)}\,p_j'(t)h'''(t).
\]
We therefore choose $h'''=p_j'$ near the wall. Let $\zeta$ be a smooth
cutoff equal to one near zero and vanishing near $t_*$. Set
\begin{equation}
\label{eq:hj}
h_j(t)=\zeta(t)\int_0^t(t-s)p_j(s)\,ds .
\end{equation}
Then $h_j''=p_j$ near the wall. Since $\phi_j$ vanishes at $t=0$,
\[
h_j(0)=h_j'(0)=0,\qquad h_j''(0)=p_j(0)=0 .
\]
The quadratic test function in Section~5.2 satisfies $h_0''(0)=1$. Here
$h_j''(0)=0$, which improves the bound on the vorticity coupling term from
$O(\eta\eps^{3/2})$ to $O(\eta\eps^2)$. No boundary layer corrector is needed.

Differentiating \eqref{eq:hj} gives
\[
h_j''-p_j=(\zeta-1)p_j+2\zeta'\int_0^tp_j(s)\,ds
+\zeta''\int_0^t(t-s)p_j(s)\,ds .
\]
Since $t\le C\rho$ and $\zeta$ equals one near zero, there exists $\rho_0>0$
independent of $j$ such that $\zeta(t)=1$ for $0<\rho<\rho_0$. By strong
convergence in the interior, the first term tends to zero in $H^1(0,t_*)$.
The $H^1$ norms of the last two terms are bounded by $C\norm{p_j}_2$. Using
also $p_j(0)=0$ and the Poincar\'e inequality, we obtain
\[
\norm{h_j''}_2=o(1),\qquad
\norm{h_j'''-p_j'}_2=o(1),\qquad
\norm{h_j'''}_2\le C\norm{p_j'}_2 .
\]

\subsubsection{Testing along the streamlines of the approximate solution}

Since $\norm{q}_2=\mathcal D/\eps$, to replace $h(t^a)$ by $h(t)$ it suffices to bound
the $L^2$ norm of the difference of their Laplacians by
$C\eta\eps\norm{h'''}_2$.

\begin{lemma}
\label{lem:zero-est}
Let $h\in H^3(0,t_*)$ vanish near $t_*$ and satisfy
$h(0)=h'(0)=h''(0)=0$. Then
\begin{equation}
\label{eq:zero-est}
\left|\int_\Om q\,\Delta h(t)\right|\le
C\Bigl(\frac{F}{\eps^2}+\eta(N+\mathcal D)\Bigr)\norm{h'''}_{L^2(0,t_*)} .
\end{equation}
\end{lemma}

\begin{proof}
Set $M=\norm{h'''}_{L^2(0,t_*)}$. Since $h''(0)=h'(0)=0$,
\begin{equation}
\label{eq:pointwise}
|h''(t)|\le t^{1/2}M,\qquad
|h'(t)|=\Bigl|\int_0^t(t-s)h'''(s)\,ds\Bigr|
\le\frac{t^{3/2}}{\sqrt3}M .
\end{equation}
In particular, for $0\le t\le C_0\eps$ we have
$|h'(t)|\le\sqrt{C_0/3}\,\sqrt{\eps}\,t\,M$. Compared with $h_0'(t)=t$ near
the wall in Section~5.2, this gives an extra factor of $\sqrt{\eps}$. By
\eqref{eq:Psi-a-Psi} and \eqref{eq:t}, in the collar we have
\[
\norm{t^a-t}_\infty\le2\norm{\Psi^a-\Psi}_\infty\le C\eta\eps,\qquad
\partial_{\rho}t^a\ge c>0,\qquad c\rho\le t^a\le C\rho .
\]
Taking $C\eta\eps<t_*$ ensures that both $h(t^a)$ and $h(t)$ are supported in
$\{t<2t_*\}$.

\smallskip
\noindent\textit{Transport terms.} Test \eqref{eq:linear-curl} with
$\Theta=h(t^a)$. Since $\Theta=\partial_n\Theta=0$ on the wall and
$T^a\Theta=0$, integration by parts with $v=J\nabla\phi$ gives
\begin{equation}
\label{eq:transport}
-\eps^2\int_\Om q\,\Delta h(t^a)=\ip{R,\Theta}
-\sigma\int_{C_i}\phi\,h'(t^a)T^a\omega^a .
\end{equation}
Section~5.2 gives $|T^a\omega^a|\le C\eta\eps^{-1}e^{-\gamma \rho/\eps}$.
Combining this bound with \eqref{eq:pointwise} and applying Hardy's inequality
to $\phi$ in the collar, we obtain
\[
\Bigl|\int_{C_i}\phi\,h'(t^a)T^a\omega^a\Bigr|
\le\frac{C\eta M}{\eps}\norm{\frac{\phi}{\rho}}_{L^2(C_i)}
\norm{\rho^{5/2}e^{-\gamma \rho/\eps}}_{L^2(C_i)}
\le C\eta\eps^2NM .
\]
Using $\norm{\nabla\Theta}_2\le CM$ in \eqref{eq:transport}, we conclude that
\[
\Bigl|\int_\Om q\,\Delta h(t^a)\Bigr|\le C\bigl(F/\eps^2+\eta N\bigr)M .
\]

\smallskip
\noindent\textit{Viscous term.} Set $A^a=|\nabla t^a|^2$. Since
$\Delta t^a=-\sigma\omega^a$,
\[
\Delta h(t^a)-\Delta h(t)
=(A^a-A)h''(t^a)+\sigma(a_0-\omega^a)h'(t^a)
+A\bigl[h''(t^a)-h''(t)\bigr]-\sigma a_0\bigl[h'(t^a)-h'(t)\bigr].
\]
By \eqref{eq:Psi-a-Psi} and \eqref{eq:deriv-est},
\[
|A^a-A|\le C\eta(\eps+e^{-c\rho/\eps}),\qquad
|a_0-\omega^a|\le C\eta(\eps+\eps^{-1}e^{-c\rho/\eps}).
\]
By \eqref{eq:pointwise}, the $L^2$ norm of the sum of the first two terms
in the expansion of $\Delta h(t^a)-\Delta h(t)$ is bounded by
\[
C\eta M\Bigl(\eps+\norm{\rho^{1/2}e^{-c\rho/\eps}}_2
+\eps^{-1}\norm{\rho^{3/2}e^{-c\rho/\eps}}_2\Bigr)\le C\eta\eps M .
\]
For the last two terms, set $t_\lambda=(1-\lambda)t+\lambda t^a$,
$0\le\lambda\le1$. Since $\partial_{\rho}t_\lambda\ge c>0$, changing variables to
$y=t_\lambda(s,\rho)$ at fixed $s$ gives
$\norm{h^{(k+1)}(t_\lambda)}_2\le CM$ for $k=1,2$. Hence
\[
\norm{h^{(k)}(t^a)-h^{(k)}(t)}_2
\le\norm{t^a-t}_\infty\int_0^1\norm{h^{(k+1)}(t_\lambda)}_2\,d\lambda
\le C\eta\eps M .
\]
Combining the two bounds gives
\begin{equation}
\label{eq:replacement}
\norm{\Delta h(t^a)-\Delta h(t)}_2\le C\eta\eps M .
\end{equation}
Pairing $\Delta h(t^a)-\Delta h(t)$ with $q$ thus gives an error bounded by
$C\eta \mathcal DM$ since $\norm{q}_2=\mathcal D/\eps$. This proves \eqref{eq:zero-est}.
\end{proof}

\subsubsection{The zero mode and completion of the proof of the compactness
lemma}

Take $h_j$ as in \eqref{eq:hj}. By \eqref{eq:Dh} and \eqref{eq:streamline},
\[
\norm{\nabla\Delta h_j(t)-A\nabla t\,p_j'(t)}_{L^2(\mathcal C)}
\le C\bigl(\norm{h_j'''-p_j'}_2+\norm{h_j''}_2\bigr)\to0 .
\]
Integrating by parts with $q_j=\Delta\Phi_j$ and using the preceding estimate
and \eqref{eq:nonzero-reduce}, we find
\[
-\int_\Om q_j\,\Delta h_j(t)
=\int_{\mathcal C}\nabla\Phi_j\cdot\nabla\Delta h_j(t)
=\int_{\mathcal C}\frac{A}{\overline{A^{-1}}(t)}\,|p_j'(t)|^2\,dx+o(1)
\ge c\norm{p_j'}_{L^2(0,t_*)}^2+o(1).
\]
The error in the second equality tends to zero by the Cauchy--Schwarz
inequality and the bound $\norm{p_j'}_2\le CN_j$. The last inequality follows
from \eqref{eq:streamline} and the uniform upper and positive lower bounds on
$A$ and $\alpha$. By Lemma~\ref{lem:zero-est} and
$\norm{h_j'''}_2\le C\norm{p_j'}_2$,
\[
c\norm{p_j'}_2^2
\le C\Bigl(\frac{F_j}{\eps_j^2}+\eta_j(N_j+\mathcal D_j)\Bigr)\norm{p_j'}_2+o(1)=o(1),
\]
where the last equality follows from \eqref{eq:DZ} and \eqref{eq:seq}.
Returning to \eqref{eq:nonzero-reduce}, we obtain
$\norm{\nabla\Phi_j}_{L^2(\mathcal C)}=o(1)$. Repeat this argument for every
$\Gamma_i$. Since $t\le C\rho$, each collar $\mathcal C$ contains the fixed
strip $\{0<\rho<t_*/C\}$ along that boundary component. On the rest of the
domain, \eqref{eq:Phi0} already gives $\nabla\Phi_j\to0$ in $L^2$. Thus
$N_j=o(1)$, contradicting $N_j=1$. This proves
Lemma~\ref{lem:compactness}. \hfill$\square$

\medskip
\noindent\textbf{Funding.} Chen Gao and Zhiwu Lin were supported in part by
the National Natural Science Foundation of China under Grant Nos.~12494541 and
12494544, respectively.

\clearpage
\section*{Declaration on the use of generative AI}

We used generative AI tools from OpenAI, including Codex, in the research
and writing of this paper. Before using these tools on this problem, we
had constructed the approximate solution for nearly circular ellipses.
The main remaining difficulty was to prove linear stability of the remainder.

On September 13, 2026, we circulated internally a draft of Gao and Lin's
work on internal layers in steady Kolmogorov flows, now available on
arXiv \cite{GaoLin}. The compactness argument in that draft led us to
approach stability by identifying the interior limit of a normalized
sequence and then excluding concentration near the walls. In particular,
it inspired our treatment of the interior in Section~\ref{sec:interior}
and our approach to estimating the nonzero modes near each wall in
Section~\ref{sec:nonzero}.

The idea for the zero-mode estimate in Section~\ref{sec:zeromode} came
from the work of Gao, Pan, Xin and Zhao on compressible Prandtl--Batchelor
flows \cite[Section~6]{GPXZ}. There the weights depend on the stream
function of the mass flux. Here we choose a test function constant along
the streamlines of the full approximate velocity. This cancels the
transport term, including its boundary layer contribution.

The AI tools contributed substantially to developing, extending and
simplifying the proof of the compactness lemma. In particular, when
we adapted the nonzero-mode estimate to a general domain, the tools
suggested the weight $A=|\nabla\Psi|^2$ and the multiplier $A^{-1}T(A\phi)$.
As shown in Section~\ref{sec:weight}, this choice cancels the pure normal second derivative in the commutator.
We proposed extending the analysis from
nearly circular ellipses to convex domains, then to smooth simply
connected domains and finally to multiply connected domains. We developed
the corresponding proofs in discussion with the AI tools. The tools
also assisted with checking calculations and drafting and revising the
manuscript.

We take responsibility for the mathematical content and the final
wording of this paper.

\end{document}